\documentclass[11pt]{article}

\usepackage[nohead,margin=1in]{geometry}
\usepackage{amssymb,amsmath,amsthm}
\usepackage{graphicx}
\usepackage{cite}
\usepackage{times}
\graphicspath{{./pics/}}
\usepackage{color}
\usepackage{algorithm,algpseudocode}
\algrenewcommand\algorithmicrequire{\textbf{Input:}}
\usepackage{booktabs}
\usepackage{bm}

\usepackage[colorlinks,linktocpage,linkcolor=blue]{hyperref}

\hypersetup{
  pdftitle={Randomized Parareal for NLS},
  pdfauthor={Qingle Lin, Zhi Zhou}
}

\numberwithin{equation}{section}
\newtheorem{theorem}{Theorem}[section]
\newtheorem{lemma}{Lemma}[section]
\newtheorem{remark}{Remark}[section]
\newtheorem{corollary}{Corollary}[section]
\newtheorem{assumption}{Assumption}[section]

\allowdisplaybreaks
\newcommand{\btheta}{\bm{\theta}}
\newcommand{\FF}{\mathcal F}
\DeclareMathOperator{\Rea}{Re}
\renewcommand{\d}{\mathrm{d}}

\def\F{\mathcal{F}}
\def\G{\mathcal{G}}
\def\e{{\rm e}}
\newcommand{\Tau}{\bm{\tau}}

\title{Randomized Time-Splitting Parareal Method for \\ Nonlinear Schr\"odinger Equations\thanks{The work is supported by National Natural Science Foundation of China (Project 12422117),
Hong Kong Research Grants Council (15302323) and an internal grant of Hong Kong Polytechnic University (Project ID: P0053938, Work Programme: \mbox{4-ZZVA}).}}
\author{%
Qingle Lin\thanks{Department of Applied Mathematics, The Hong Kong Polytechnic University, Kowloon, Hong Kong, P.R. China\newline (\texttt{qingle.lin@connect.polyu.hk, zhizhou@polyu.edu.hk})}
\and Zhi Zhou\footnotemark[2]
}
\date{}

\begin{document}

\maketitle
\begin{abstract}
Parareal is a widely used parallel-in-time algorithm for solving
evolution problems, but it can suffer from slow convergence or
instability for nonlinear dispersive equations. Designing
inexpensive coarse propagators that ensure rapid convergence
remains a challenging problem, particularly for solutions with
limited spatial regularity. In this work, we propose and analyze a randomized time-splitting parareal method for nonlinear Schr\"odinger equations on $\mathbb{T}^d$, $d\in\{1,2,3\}$, with a broad class of nonlinearities of the form $f(|u|^2)u$. The method uses a Monte Carlo randomized Lie splitting (MC-rLie) scheme as its coarse propagator. Assuming an exact fine propagator, we establish convergence under $H^2$ spatial regularity, with no additional regularity requirements as the parareal iteration proceeds. When the number of samples satisfies $M\sim\Tau^{-1}$, where $\Tau$ is the coarse time-step size, the spatial $L^2$ error, maximized over the coarse time nodes, is $O(\Tau^{2+k\alpha})$ in the $p$-th mean, for every fixed $2\leq p<\infty$ and iteration index $k$. Here $\alpha=\min\{1,(4-d/2)\sigma\}$, with $\sigma\in(1/4,1/2]$ characterizing the admissible singularity of the derivatives of $f$ at the origin. Thus, the initial coarse approximation is second-order accurate, and each parareal correction improves the established error bound by a factor of $\Tau^\alpha$. In particular, when $\sigma\in [2/5,1/2]$, the bound becomes $O(\Tau^{2+k})$ for $1\leq d\leq 3$. The analysis uses the cancellation of centered sampling errors through martingale estimates. Since the sampling budget scales with the number of coarse time intervals, processors used for parallel fine propagation can be reused for parallel sample evaluations during the sequential coarse correction. Numerical experiments with cubic, fractional-power, and exponential nonlinearities support the theoretical convergence estimates and demonstrate faster convergence than that obtained with several conventional coarse propagators.


\end{abstract}

\section{Introduction}
In this paper, we develop a parareal algorithm and analyze its robust convergence for the nonlinear Schr\"{o}dinger equation (NLS)
\begin{equation}\label{eqn:nls}
    {i}\partial_t u + \Delta u = \mu f(|u|^2)u
    \qquad \text{with}\quad u(0) = u_0,
\end{equation}
on the $d$-dimensional torus $\mathbb{T}^d = (\mathbb{R}/2\pi\mathbb{Z})^d$, where $d \in \{1,2,3\}$ and $\mu \in \mathbb{R}$.
NLS equations have a wide range of applications in physics~\cite{Sulem:1999}, including nonlinear optics~\cite{hasegawa1973transmission}, Bose--Einstein condensates~\cite{dalfovo1999theory}, deep-water waves~\cite{zakharov1968stability}, and plasma physics~\cite{BERGE1998259}, to name but a few.
Numerical approximations of~\eqref{eqn:nls} usually rely on sequential time-stepping schemes \cite{MR2047194,BaoWang2024,Bao:2026,MR0744922,MR2429878,OstermannSchratz:2018}, which advance the solution one step at a time. The resulting temporal dependencies restrict parallelism and can create a substantial computational bottleneck, particularly in long-time simulations. Meanwhile, physical constraints on processor clock speeds have made further gains in computational performance increasingly reliant on exploiting larger numbers of processing cores \cite{GanderWuZhou:2025}.

Parallel-in-time (PinT) methods are designed to overcome the sequential bottleneck of conventional time integration by introducing concurrency in the temporal direction. They have attracted sustained interest over the past two decades as a means of accelerating large-scale evolution simulations, particularly when spatial parallelism reaches its scalability limit, although their origins date back to the pioneering work of Nievergelt in 1964 \cite{Nievergelt:1964}. A broad range of approaches has since emerged, drawing on ideas from multiple shooting, waveform relaxation, time-domain decomposition, and multigrid. Representative methods include parareal \cite{LionsJacquesMaday:2001, GanderVandewalle:2007}, multigrid reduction in time (MGRIT) \cite{Falgout:2014,Dobrev:2017}, the parallel full approximation scheme in space and time (PFASST) \cite{EmmettMinion:2012,Minion:2015}, and diagonalization-based methods \cite{GanderWu:2019, BanjaiPeterseim:2012, WuZhouZhou:2022}. These methods employ different mechanisms to expose temporal parallelism, ranging from iterative corrections and multilevel procedures to algebraic decoupling and transform techniques. They have been successfully applied to a variety of evolution problems. For a comprehensive overview of their historical development, theoretical foundations, and applications, we refer to \cite{GanderWuZhou:2025} and the references therein.

The parareal algorithm~\cite{LionsJacquesMaday:2001}, one of the most widely studied PinT methods, combines an inexpensive coarse propagator (CP), applied sequentially, with an accurate but more expensive fine propagator (FP), applied in parallel across time subintervals. At each iteration, the parallel fine propagations provide corrections for a sequential coarse sweep that updates the initial values for the time subintervals. Through this iterative process, parareal aims to recover the accuracy of sequential fine integration at a lower wall-clock cost, with its efficiency depending critically on the relative costs of the two propagators and the number of iterations required for convergence. Parareal and its variants have been applied to a range of scientific computing problems, including molecular dynamics~\cite{Baffico:2002}, incompressible flow simulations~\cite{MR2235770}, plasma turbulence simulations~\cite{Samaddar:2010}, and quantum optimal control~\cite{MadaySalomonTurinici:2007}.

Despite these successful applications, establishing convergence guarantees for parareal remains challenging for nonlinear dispersive problems, particularly when solutions have limited regularity. Classical analyses provide convergence results for linear problems and nonlinear ODEs~\cite{GanderVandewalle:2007,GanderHairer:2008}. For linear PDEs, favorable convergence properties have been established for diffusive problems~\cite{GanderVandewalle:2007,WuZhou:2015,YangYuanZhou:2023}, whereas wave-dominated problems can exhibit slow convergence or instability associated with phase errors in the CP~\cite{Ruprecht:2018}. Solution regularity poses a further challenge: in classical PDE convergence estimates, the regularity requirements on the initial data may increase with the number of parareal iterations~\cite{Bal:2005,DaiMaday:2013}. For semilinear parabolic problems, parabolic smoothing can be exploited to establish convergence under fixed regularity assumptions~\cite{LiLinWuZhou:2026}. However, this smoothing mechanism is unavailable for dispersive equations such as the NLS~\eqref{eqn:nls}, preventing a direct extension of the same approach. These difficulties motivate the development of CPs and convergence analyses for nonlinear dispersive PDEs under limited regularity assumptions.

In our preceding work \cite{LinZhou:2026}, we investigated the design of CPs for the NLS~\eqref{eqn:nls} that ensure robust linear convergence of parareal with an exact FP. For a coarse time step $\Tau$, we considered exponential integrators of the form
\begin{equation}\label{eq:cp-form}
    \G_{\Tau}(v)
    = e^{i\Tau\Delta}v + \Phi_{\Tau}(v),
\end{equation}
where $\Phi_{\Tau}$ approximates the nonlinear contribution. The analysis relies on stability and propagator defect estimates in the same Sobolev space: for some $r>d/2$ and $\gamma\in(0,1]$, we assume that for all $u,v\in \{w\in H^r(\mathbb{T}^d):\|w\|_{H^r}\leq R\}$,
\begin{align}
    \|\Phi_{\Tau}(u)-\Phi_{\Tau}(v)\|_{H^r}
    &\leq C_R\Tau\|u-v\|_{H^r},
    \label{eqn:cp-stability}\\
    \|(\F_{\Tau}-\G_{\Tau})(u)
      -(\F_{\Tau}-\G_{\Tau})(v)\|_{H^r}
    &\leq C_R\Tau^{1+\gamma}\|u-v\|_{H^r},
    \label{eqn:defect}
\end{align}
where $\F_{\Tau}$ is the exact solution operator and $C_R$ is independent of $\Tau$, $u$, and $v$. Under these assumptions, we proved in~\cite[Theorem 4.1]{LinZhou:2026} that, for $u\in C([0,T];H^r(\mathbb{T}^d))$,
\begin{equation}\label{eqn:convg-LRI}
\max_{1\leq n\leq N_c} \|U_n^k-u_n\|_{H^r}\leq C_1(C_2\Tau^\gamma)^k,
\end{equation}
where $U_n^k$ is the parareal approximation after $k$ iterations and $u_n=u(n\Tau)$, with $N_c\Tau=T$. Thus, for sufficiently small $\Tau$, parareal converges linearly under spatial regularity assumptions that remain fixed as $k$ increases. Suitable exponential low-regularity integrators (ELRIs) provide CPs satisfying~\eqref{eqn:cp-stability}--\eqref{eqn:defect}. These methods admit error estimates in $H^r$ controlled by the $H^r$ norm of the initial datum, without requiring higher Sobolev norms~\cite{li2021convergence,OstermannSchratz:2018,LiSchratzZivcovich:2023,WuYao:2022}. Specifically, in~\cite[Sections 3 and 4]{LinZhou:2026}, we verified these conditions for the one-dimensional quadratic and cubic NLS equations, using the ELRI of~\cite{OstermannSchratz:2018} (with $r>1/2$ and $\gamma=1$) and a modified version of the ELRI in~\cite{WuYao:2022} (with $r>3/2$ and $\gamma=1$) as CPs, respectively.

However, convergence without loss of spatial regularity is not a generic property of low-regularity integrators for NLS equations. Both the construction of suitable schemes and the attainable convergence rates depend on the spatial dimension and the form of the nonlinearity. Establishing the same-space estimates~\eqref{eqn:cp-stability}, \eqref{eqn:defect} therefore requires model-specific design and analysis \cite{li2021convergence,OstermannSchratz:2018,LiSchratzZivcovich:2023,WuYao:2022}. Moreover, avoiding derivative loss may involve multiple nonlinear correction terms and repeated Fourier transforms, increasing the per-step cost. Such costs are particularly restrictive for a CP, whose computational efficiency is essential to achieving an overall parallel speedup. These considerations motivate the present work: to develop effective CPs that ensure robust convergence for the NLS~\eqref{eqn:nls} in spatial dimensions $d=1,2,3$ and with general nonlinearities, while remaining computationally inexpensive.

Our main contribution is a randomized time-splitting parareal algorithm that exploits parallelism in both the fine and coarse propagation stages. In classical parareal, the fine propagations over different coarse time intervals can be performed in parallel, whereas the coarse correction sweep remains sequential, potentially leaving many processors idle. To make use of these computational resources, we propose the Monte Carlo randomized Lie splitting (MC-rLie) scheme as the CP. Within each coarse time interval, the independent randomized Lie splitting~(rLie) samples can be evaluated in parallel and subsequently averaged. Thus, the proposed algorithm exploits parallelism across time subintervals for the FP and across random samples for the CP. The same pool of processors can be used in both stages, allowing for more efficient resource utilization. Randomness has also been incorporated into other variants of parareal, but in different ways. Stochastic Parareal~\cite{PentlandEtAl2023,PentlandTamborrinoSullivan:2023} samples candidate initial values at subinterval interfaces and propagates them with the FP to accelerate convergence, whereas Prob-GParareal~\cite{GattiglioEtAl2026} uses Gaussian process models of the coarse correction to propagate numerical uncertainty. In contrast, our method averages independent rLie steps to improve the CP while preserving the classical parareal correction.

The additional parallelism also improves the accuracy of the CP. We show that the mean rLie propagator has a third-order local defect in $L^2(\mathbb T^d)$, while the MC-rLie propagator has centered fluctuations with variance $O(M^{-1}\Tau^4)$. By exploiting the martingale structure of the sampling errors, we establish a maximal $L^p$ convergence estimate of order $O(\Tau^2+\sqrt{p/M}\Tau^{3/2})$ for the sequential MC-rLie scheme. The analysis requires only $H^2$ spatial regularity of the exact solution and accommodates a range of nonlinearities. Building on these estimates, we establish convergence of the randomized time-splitting parareal algorithm with an exact FP. For example, let $\sigma$ denote the regularity parameter of the nonlinearity in Assumption~\ref{asmpt:f}, and set $\alpha=\min\{1,(4-d/2)\sigma\}$. Under Assumptions~\ref{asmpt:u} and~\ref{asmpt:f}, we show that, for any fixed confidence level $1-\delta$,
\begin{equation*}
\max_{0\leq n\leq N_c}
\|U_n^k-u_n\|_{L^2(\mathbb T^d)}\le C_0\big(C_1(\Tau^{\alpha}+\sqrt{{\Tau}\log (2/\delta)/{M}})\big)^k
(\Tau^2+\sqrt{{\log(2/\delta)}/{M}}\Tau^{3/2}),
\end{equation*}
where the constants are independent of the iteration number $k$ and the sample size $M$. In particular, choosing $M\sim\Tau^{-1}$ yields an error bound of order $O(\Tau^{2+k\alpha})$ for fixed $k$ and confidence level, with the convergence factor of $O(\Tau^\alpha)$ for the parareal iteration. When $\sigma\in [2/5,1/2]$, we have $\alpha=1$ in all spatial dimensions $d\in\{1,2,3\}$, yielding $O(\Tau^{2+k})$ and thus one additional order per iteration. Importantly, the required spatial regularity of the exact solution remains fixed at $H^2(\mathbb T^d)$, independently of the iteration index $k$. The choice $M\sim\Tau^{-1}$ also has a natural computational interpretation. Since $N_c=T/\Tau$, the number of samples has the same asymptotic scaling as the number of coarse time intervals. Thus, a processor pool sized for concurrent fine propagations can be reused for concurrent sample evaluations within each coarse step. Although the coarse sweep remains sequential across time intervals, this reuse of processors offers the potential to improve convergence with a limited increase in coarse-sweep wall-clock cost.

We further present numerical experiments for cubic, fractional-power, and exponential nonlinearities in one and two spatial dimensions. The results support the theoretical convergence rates and show that the proposed CP can substantially reduce the number of parareal iterations relative to CPs based on several classical splitting and exponential integration methods.

The remainder of the paper is organized as follows. Section~2 introduces the rLie, mean rLie, and MC-rLie propagators. Section~3 establishes the sequential MC-rLie scheme's stability and convergence properties. Section~4 presents the randomized parareal algorithm and its convergence analysis. Section~5 reports the numerical experiments.

\section{Preliminaries and randomized Lie splitting}
\label{sec:RLS}
In this section, we state the assumptions on the exact solution
and the nonlinearity, introduce the rLie, mean rLie, and MC-rLie propagators, and define the sampling framework used in the
subsequent parareal algorithm.

\begin{assumption}\label{asmpt:u}
For some $T>0$ and $R>0$, the solution of~\eqref{eqn:nls} satisfies $u\in C([0,T];H^2(\mathbb{T}^d))$ and
$\sup_{0\leq t\leq T} \| u(t)\|_{H^2} \leq R$.
\end{assumption}

\begin{assumption}\label{asmpt:f}
The function $f$ belongs to $C([0,\infty);\mathbb{R})\cap W_{\rm loc}^{2,\infty}((0,\infty))$. There exists a fixed $\sigma\in(1/4,1/2]$ such that, for every $A>0$,
\begin{equation}\label{eqn:a_f}
\|f\|_{L^\infty(0,A)}
    +\operatorname*{ess\,sup}_{0<\rho<A}
    \bigl(\rho^{1-\sigma}|f'(\rho)|+\rho^{2-\sigma}|f''(\rho)|\bigr)
    <\infty.
\end{equation}
\end{assumption}

The restriction $\sigma\leq1/2$ in Assumption~\ref{asmpt:f} is merely a convenient normalization: if~\eqref{eqn:a_f} holds for an exponent greater than $1/2$, it also holds with $\sigma=1/2$ on every bounded interval. The parameter $\sigma$ controls the admissible singularity of the derivatives of $f$ at the origin. Assumption~\ref{asmpt:f} includes a broad class of commonly studied NLS nonlinearities. For example, $f(\rho)=\rho$ and $f(\rho)=\rho^2$ yield the cubic and quintic NLS, respectively~\cite{MR2651381,MR2931275}. For $c>0$, the choices $f(\rho)=\rho/(1+c\rho)$ and $f(\rho)=\e^{c\rho}-1$ give the saturable NLS~\cite{jakubowski1997information,MR3708271} and the exponential NLS~\cite{MR2568809,MR4778235}, respectively.

Throughout, constants may change from line to line and may depend on $d,\mu,\sigma$, and $f$, but are independent of $\Tau,M,n,k$, and the sampled values. Set $s_0=15/8$ and $B=R+1$. Since $d\in\{1,2,3\}$, we have $d/2<s_0<2$ and the Sobolev embedding $H^{s_0}(\mathbb{T}^d)\hookrightarrow L^\infty(\mathbb{T}^d)$. We will frequently use the following estimates:
\begin{equation}\label{eqn:two_est}
    \|(\e^{it\Delta}-\e^{is\Delta})w\|_{L^2}
    \leq |t-s|\|w\|_{H^2},
    \qquad
    \|w\|_{H^{s_0}}
    \leq \|w\|_{L^2}^{1/16}\|w\|_{H^2}^{15/16}.
\end{equation}

For a scalar function $g$, we write $P_g(w)=g(|w|^2)w$; in particular, $P_f(u)$ is the nonlinear term in~\eqref{eqn:nls}, apart from the coefficient $\mu$.

Let $\Tau>0$ be the coarse time-step size, and define $T_n=n\Tau$ for $0\leq n\leq N_c$, where $N_c\Tau=T$. Write $u_n=u(T_n)$. We denote the exact flow by $F_s$, which satisfies the Duhamel formula
\begin{equation}\label{eqn:duhamel}
    F_s(v)=\e^{is\Delta}v-i\mu\int_0^s \e^{i(s-r)\Delta}f(|F_r(v)|^2)F_r(v)\,\d r.
\end{equation}
In particular, $F_{\Tau}(u_n)=u_{n+1}$ for $0\leq n<N_c$. Assumption~\ref{asmpt:u} ensures that the exact solution with initial value $u_0$ exists on $[0,T]$. Local existence of the exact flow, with a lifespan uniform over bounded subsets of $H^2$, will be established in Lemma~\ref{lem:local-exact-flow}.

All random variables introduced below are defined on a common probability space $(\Omega,\mathcal F,\mathbb P)$. We define the nonlinear flow and the rLie propagator by
\begin{equation}\label{eqn:rlie}
    N_s(w)=\e^{-i\mu s f(|w|^2)}w,\qquad
    G_{\Tau}^{\theta}(v)=\e^{i(1-\theta)\Tau\Delta}N_{\Tau}(\e^{i\theta\Tau\Delta}v),
\end{equation}
where $\theta\sim U(0,1)$ is uniformly distributed on $(0,1)$. The deterministic choices $\theta=0$ and $\theta=1/2$ recover Lie and Strang splitting, respectively~\cite{Trotter1959,Strang1968}. For sufficiently smooth nonlinearities, the classical first-order convergence of Lie splitting and second-order convergence of Strang splitting typically require $H^2$ and $H^4$ solution regularity, respectively.

We decompose $G_{\Tau}^{\theta}$ into its mean and a centered fluctuation,
\begin{equation}\label{eqn:error_splitting}
\begin{aligned}
    G_{\Tau}^{\theta} (v) &= \e^{i\Tau \Delta } v + \e^{i(1-\theta)\Tau \Delta} (N_{\Tau} -I ) (\e^{i\theta \Tau \Delta} v)\\
    &= \e^{i\Tau \Delta } v +\int_0^{1} \e^{i(1-\eta)\Tau \Delta} (N_{\Tau} -I ) (\e^{i\eta \Tau \Delta} v)\, \d \eta + \xi_{\Tau}^{\theta}(v)=: \overline{G}_{\Tau} (v) + \xi_{\Tau}^\theta (v).
    \end{aligned}
\end{equation}
We refer to $\overline{G}_{\Tau}$ as the mean rLie solver.
For each fixed input $v$, it satisfies
$$\overline{G}_{\Tau}(v)=\mathbb E_\theta[G_{\Tau}^{\theta}(v)] \quad \text{and}\quad \mathbb E[\xi_{\Tau}^{\theta}(v)]=0.$$

On each coarse interval $[T_n,T_{n+1}]$, we draw $M$ independent samples $(\theta_{n,m})_{m=1}^M$ from $U(0,1)$, independently across coarse intervals, and approximate $\overline{G}_{\Tau}$ by the MC-rLie propagator
\begin{equation}\label{eqn:arlie}
    G_{\Tau}^{\btheta_n}(v)
    :=\frac1M\sum_{m=1}^M G_{\Tau}^{\theta_{n,m}}(v)
    \quad \text{with} \quad
    \btheta_n=(\theta_{n,1},\ldots,\theta_{n,M}).
\end{equation}
The corresponding sequential approximation is defined recursively by
\begin{equation}\label{eqn:seq_rLie}
    v_{n+1} = G_{\Tau}^{\btheta_n} (v_n),\quad v_0 = u_0.
\end{equation}
Averaging the decomposition~\eqref{eqn:error_splitting} over the samples gives
\begin{equation}\label{eqn:average Lie}
    G_{\Tau}^{\btheta_n} (v) = \overline{G}_{\Tau} (v) + \xi_{\Tau}^{\btheta_n} (v)\quad \text{with}\quad \xi_{\Tau}^{\btheta_n}(v) := \frac1M \sum_{m=1}^{M} \xi_{\Tau}^{\theta_{n,m}} (v).
\end{equation}

To track the samples, we introduce the time filtration $\FF_n$ and the within-batch filtration $\FF_{n,m}$:
\begin{align}
\FF_n&=\sigma(\theta_{j,m}:0\le j<n,\ 1\le m\le M),\nonumber\\
\FF_{n,m}&=\sigma(\FF_n,\theta_{n,1},\ldots,\theta_{n,m}),
 \quad 0\le m\le M.\label{eqn:subfiltration}
\end{align}
Thus, $\FF_{n,0}=\FF_n$ and $\FF_{n,M}=\FF_{n+1}$. The input $v_n$ is $\FF_n$-measurable. In the parareal algorithm, the random batch on each interval will be sampled once and kept fixed throughout all iterations.

\section{Error analysis of the sequential scheme}
\label{sec:sequential}
In this section, we analyze the sequential MC-rLie scheme \eqref{eqn:seq_rLie} under Assumptions~\ref{asmpt:u} and~\ref{asmpt:f}. The analysis separates the local error into the deterministic defect of the mean rLie propagator and a centered sampling fluctuation. We first establish stability and local error estimates, and then derive uniform pathwise bounds and $L^p(\Omega)$ bounds for the maximum-in-time $L^2$ error in Theorem~\ref{thm:sequential-convergence}. For each fixed $2\leq p<\infty$, the latter bounds combine a deterministic contribution of order $\Tau^2$ with a sampling contribution of order $M^{-1/2}\Tau^{3/2}$. The dependence of these bounds on $p$ further leads to high-probability error estimates in Corollary~\ref{cor:sequential-high-probability}.

\subsection{Stability estimates}

We begin with a weighted derivative estimate that allows us
to control nonlinear compositions despite the possible
singularity of $f'$ and $f''$ at the origin.
This estimate leads to $H^2$ growth bounds and $L^2$
stability for the numerical propagators.

The following estimate is a complex-valued, periodic analogue of the
Bernis interpolation inequality. See \cite[Theorem~1]{Bernis1996} for
a detailed proof in the real-valued setting; the complex-valued
periodic case follows by a similar argument.

\begin{lemma}\label{lem:weighted ''}
    Let $q\in (1/2,1]$, $w\in H^2 (\mathbb{T}^d)$, and $1\leq j \leq d.$ Then
    \begin{equation}\label{eqn:weighted}
        \big\| |w|^{q-1} |\partial_j w|^2 \big\|_{L^2} \leq \frac{3}{2q-1} \|w \|_{L^\infty}^q \| \partial_j^2 w\|_{L^2}.
     \end{equation}
\end{lemma}

The weighted estimate yields the following composition
bounds for $P_g(w)=g(|w|^2)w$.
\begin{lemma}\label{lem:tame composition}
    Let $g:[0,\infty)\to \mathbb{C}$ satisfy the regularity and weighted bounds in Assumption~\ref{asmpt:f}. If $w\in H^2 (\mathbb{T}^d)$ and $\|w\|_{L^\infty}\leq L$, then there exists a constant $C_L>0$ such that
    \begin{equation}\label{eqn:lem1}
        \|P_g(w)\|_{H^2} \leq C_L \|w\|_{H^2}.
    \end{equation}
    Moreover, for any $w,z\in L^{\infty}(\mathbb{T}^d)$ satisfying $\|w\|_{L^\infty}, \|z\|_{L^\infty}\leq L$, there exists a $C_L>0$ such that
    \begin{equation}\label{eqn:lem2}
        \| P_g (w) - P_g(z)\|_{L^2} \leq C_L \|w-z\|_{L^2}.
    \end{equation}
    \end{lemma}

\begin{proof}
We first prove~\eqref{eqn:lem1}. Since $g'$ or $g''$ may become singular at $0$, we first consider the smooth case $w\in C^\infty (\mathbb{T}^d)$ and define $g_{\varepsilon}(|w|^2) = g(|w|^2+\varepsilon^2)$. A direct computation gives
\begin{equation}\label{eqn:w'}
            |\partial_j |w|^2|\leq 2|w||\partial_j w|,\quad |\partial_j^2|w|^2| \leq 2|\partial_jw|^2 +2|w||\partial_j^2w|.
        \end{equation}
Furthermore, we compute
\begin{equation*}
\begin{aligned}
    \partial_j^2 P_{g_{\varepsilon}}(w)  &= g_{\varepsilon} (|w|^2) \partial_j^2 w + 2 g_{\varepsilon}'(|w|^2)(\partial_j |w|^2) \partial_j w \\
    &\quad + g_{\varepsilon}'(|w|^2) (\partial_j^2 |w|^2) w + g_{\varepsilon}''(|w|^2) (\partial_j |w|^2)^2w.
    \end{aligned}
\end{equation*}
Using~\eqref{eqn:w'}, we obtain
\begin{equation*}
\begin{aligned}
    |  \partial_j^2 P_{g_{\varepsilon}}(w)| &\leq |g_{\varepsilon}(|w|^2)| |\partial_j^2 w|  + C |g'_{\varepsilon}(|w|^2)||w| |\partial_j w|^2  \\
    &\quad + C |g'_{\varepsilon} (|w|^2)| |w|^2 |\partial_j^2 w| + C |g''_{\varepsilon}(|w|^2)| |w|^3 |\partial_j w|^2.
    \end{aligned}
\end{equation*}
By Assumption~\ref{asmpt:f}, we have
\begin{equation*}
    |g'_{\varepsilon}(|w|^2)| \leq C_L (|w|^2 +\varepsilon^2)^{\sigma-1},\quad  |g''_{\varepsilon}(|w|^2)| \leq C_L (|w|^2 +\varepsilon^2)^{\sigma-2}.
\end{equation*}
Therefore, using $\|w\|_{L^\infty}\leq L$,
\begin{equation*}
    |  \partial_j^2 P_{g_{\varepsilon}}(w)| \leq C_L |\partial_j^2 w| + C_L (|w|^2+ \varepsilon^2)^{\sigma-\frac12} |\partial_j w|^2.
\end{equation*}
Applying Lemma~\ref{lem:weighted ''} with $q=2\sigma >1/2$ yields
\begin{equation*}
    \big\| (|w|^2+ \varepsilon^2)^{\sigma-\frac12} |\partial_j w|^2 \big\|_{L^2} \leq C_{\sigma} (\|w\|_{L^\infty}^2 + \varepsilon^2)^\sigma \|\partial_j^2 w\|_{L^2}.
\end{equation*}
Consequently, $\|  \partial_j^2 P_{g_{\varepsilon}}(w)\|_{L^2} \leq C_L \| \partial_j^2 w\|_{L^2} $ holds, where $C_L$ is independent of $\varepsilon$. Combining this with $\| P_{g_{\varepsilon}} (w)\|_{L^2} \leq C_L \| w\|_{L^2}$ gives
$\| P_{g_{\varepsilon}} (w)\|_{H^2} \leq  C_L \|w\|_{H^2}$. Passing to the limit $\varepsilon\to0$ and then using a standard density argument gives~\eqref{eqn:lem1} for every $w\in H^2(\mathbb{T}^d)$.

We next prove~\eqref{eqn:lem2}. It suffices to show that $\sup_{|\xi| \leq L} |DP_g (\xi)| \leq C_L$. For $\xi,h \in \mathbb{C}$ with $\xi \neq 0$, we have $ D P_g (\xi) h =  g(|\xi|^2) h + 2 g'(|\xi|^2) {\Rea} (\overline{\xi}h)\xi. $
Hence, by Assumption~\ref{asmpt:f},
\begin{equation}\label{eqn:DP_g}
    |D P_g (\xi) h| \leq (|g(|\xi|^2)| + 2 |g'(|\xi|^2)| |\xi|^2) |h| \leq C_L(1 + |\xi|^{2\sigma})|h|\leq C_L |h|.
\end{equation}
At $\xi=0$, the continuity of $g$ at the origin gives $DP_g (0) = g(0)I$. Thus $DP_g$ is uniformly bounded when $|\xi|\leq L$. Applying the fundamental theorem of calculus gives $    |P_g(w)-P_g(z)|=\big|\int_0^1 DP_g\bigl(z+s(w-z)\bigr)(w-z)\,\d s \big|\leq C_L|w-z|. $
Taking the $L^2$-norm proves~\eqref{eqn:lem2}.
\end{proof}

We next apply these bounds to the nonlinear increment
$N_{\Tau}-I$. The factor $\Tau$ in the resulting estimates
will be essential for stability over multiple time steps.
\begin{lemma}\label{lem:nonlinear-flow}
    For $0<\Tau \leq1$ and $\| w\|_{L^\infty},\|z\|_{L^\infty}\leq L$, there exists a constant $C_L>0$, independent of $\Tau$, such that
    \begin{align}
        \| (N_{\Tau}-I) (w)\|_{H^2} &\leq C_L \Tau \|w\|_{H^2}, \label{eqn:N-H2}\\
      \| (N_{\Tau}-I) (w) - (N_{\Tau}-I) (z) \|_{L^2}   & \leq C_L \Tau \|w-z\|_{L^2}. \label{eqn:N-Lip}
    \end{align}
\end{lemma}

\begin{proof}
Let $g_{\Tau} (\rho) = \e^{-i\mu \Tau f(\rho)}-1.$ Its derivatives up to second order satisfy
\begin{equation*}
|g_{\Tau}|\le |\mu|\Tau|f|,\quad
 |g_{\Tau}'|\le |\mu|\Tau|f'|,\quad
 |g_{\Tau}''|\le |\mu|\Tau|f''|+\mu^2\Tau^2|f'|^2.
\end{equation*}
Since $0< \Tau \leq 1$, it follows that $g_{\Tau}/\Tau$ satisfies the assumptions of Lemma~\ref{lem:tame composition}. Applying Lemma~\ref{lem:tame composition} therefore yields \eqref{eqn:N-H2} and \eqref{eqn:N-Lip}.
\end{proof}

Combining the nonlinear increment estimates with the
unitarity of the linear flow gives stability bounds that
are uniform in the sample size and the sampled parameters.

\begin{lemma}\label{lem:H2_stab}
     For every $L>0$, there exists a constant $C_L>0,$ independent of $\Tau,~M,$ and the realization of $\btheta$, such that, for all $v\in H^2 (\mathbb{T}^d)$ satisfying $\|v\|_{H^{s_0}} \leq L$ and $0<\Tau \leq 1$, it holds that
    \begin{equation}\label{eqn:H2_growth}
        \|G_{\Tau}^{\btheta} (v)\|_{H^2} \leq (1+C_L \Tau) \|v\|_{H^2}.
    \end{equation}
In addition, if $\|w\|_{H^{s_0}}\leq L$, then
\begin{align}
 &\|G_{\Tau}^{\btheta}(v)-G_{\Tau}^{\btheta}(w)
            -\e^{i\Tau\Delta}(v-w)\|_{L^2}
 \le C_L\Tau\|v-w\|_{L^2},\label{eqn:G-nonlinear-Lip}\\
 &\|G_{\Tau}^{\btheta}(v)-G_{\Tau}^{\btheta}(w)\|_{L^2}
 \le(1+C_L\Tau)\|v-w\|_{L^2}.\label{eqn:G-stab}
\end{align}
The same two estimates also hold for a single $\theta\in [0,1]$ and for $\overline{G}_{\Tau}$.
\end{lemma}

\begin{proof}
Recall that we take $s_0=15/8>d/2$ when $d\leq 3. $
By the Sobolev embedding and unitarity of $\e^{it\Delta }$, we have $\|\e^{i\theta\Tau\Delta}v\|_{L^\infty}\le C\|v\|_{H^{s_0}}\le CL$,
uniformly in $\theta$. Writing
\begin{equation*}
     G_{\Tau}^\theta(v)=\e^{i\Tau\Delta}v+
 \e^{i(1-\theta)\Tau\Delta}(N_{\Tau}-I)(\e^{i\theta\Tau\Delta}v),
\end{equation*}
and applying \eqref{eqn:N-H2} to the second term yields~\eqref{eqn:H2_growth} for a single $\theta$. Subtracting this identity for $v,w$ and applying~\eqref{eqn:N-Lip} gives~\eqref{eqn:G-nonlinear-Lip}. Combining this estimate with the unitarity of $\e^{i\Tau\Delta}$ immediately yields~\eqref{eqn:G-stab}. Since all estimates are uniform in $\theta$, they are preserved under averaging.
\end{proof}

\subsection{Local errors and sampling fluctuations}
We now estimate the two terms in the local error decomposition
$G_{\Tau}^{\btheta}(v)-F_{\Tau}(v)=
(\overline{G}_{\Tau}(v)-F_{\Tau}(v))
    +\xi_{\Tau}^{\btheta}(v)$.
We first establish an $O(\Tau^2)$ local error bound that holds
uniformly over all samples. This estimate will also be used
to prove the sharper local bound for the MC-rLie propagator.

\begin{lemma}\label{lem:G_LTE}
There exist constants $C_R>0$ and $\Tau_0 >0$ such that, for $v =u(t),~t+\Tau \leq T,$ and any realization of $\btheta$,
\begin{equation}\label{eqn:G_LTE}
\| G_{\Tau}^{\btheta} (v) - F_{\Tau} (v)\|_{L^2} \leq C_R \Tau^2,\quad 0<\Tau \leq \Tau_0.
    \end{equation}
\end{lemma}

\begin{proof}
For a single $\theta$, we decompose the local error as
\begin{equation}\label{eqn:I123}
\begin{aligned}
 \mathrm I_1={}&\e^{i(1-\theta)\Tau\Delta}
 \bigl[\e^{-i\mu\Tau f(|\e^{i\theta\Tau\Delta}v|^2)}-1
              +i\mu\Tau f(|\e^{i\theta\Tau\Delta}v|^2)\bigr]
                   \e^{i\theta\Tau\Delta}v,\\
 \mathrm I_2={}&-i\mu\bigl[\Tau\e^{i(1-\theta)\Tau\Delta}
               P_f(\e^{i\theta\Tau\Delta}v)
 -\int_0^{\Tau}\e^{i(\Tau-s)\Delta}P_f(\e^{is\Delta}v)\d s\bigr],\\
 \mathrm I_3={}&i\mu\int_0^{\Tau}\e^{i(\Tau-s)\Delta}
               \bigl[P_f(u(t+s))-P_f(\e^{is\Delta}v)\bigr]\d s.
\end{aligned}
\end{equation}
Then $G_{\Tau}^\theta(v)-F_{\Tau}(v)=\mathrm I_1+\mathrm I_2+\mathrm I_3$. Then we estimate the three terms separately.

Now we begin with the estimate for $\mathrm{I}_1$.  Since $|\e^{-iy}-1+iy|\leq |y|^2$ holds for $y\in \mathbb{R}$,
\begin{equation*}
\begin{aligned}
    \|{\mathrm I_1}\|_{L^2} &\leq \| \e^{-i\mu \Tau f(|\e^{i\theta \Tau \Delta}v|^2)}-1+i\mu \Tau f(|\e^{i\theta \Tau \Delta}v|^2)\|_{L^2} \|\e^{i\theta \Tau \Delta}v\|_{L^\infty} \\
    &\leq C|\mu|^2 \Tau^2 \|f(|\e^{i\theta\Tau \Delta}v|^2)\|_{L^\infty}^{2} \|v\|_{H^2}.
    \end{aligned}
\end{equation*}
By Assumption~\ref{asmpt:u} and~\ref{asmpt:f}, we have $\|v\|_{H^2}\leq R$ and $\|f\|_{L^\infty(0,CR^2+1)}<\infty$, then $\|{\mathrm I_1}\|_{L^2}\leq C_R \Tau^2$.

Next, factoring out the unitary operator $\e^{i\Tau\Delta}$, we obtain for $\mathrm{I}_2$
\begin{equation*}
\begin{aligned}
    &\,\quad |\mu| \| \int_0^{\Tau} \e^{-i\theta\Tau \Delta} (P_f(\e^{i\theta \Tau \Delta}v)-P_f(\e^{is\Delta}v))  + (\e^{-i\theta \Tau \Delta}-\e^{-is\Delta})P_f(\e^{is\Delta} v)\, \d s\|_{L^2}\\
    &\leq |\mu| \Tau \sup_{0\leq s \leq \Tau} \|P_f(\e^{i\theta \Tau \Delta}v)-P_f(\e^{is\Delta}v)\|_{L^2} + |\mu| \Tau\sup_{0\leq s\leq \Tau} \| (\e^{-i\theta \Tau \Delta}-\e^{-is\Delta})P_f (\e^{is\Delta} v)\|_{L^2}.
    \end{aligned}
\end{equation*}
We apply~\eqref{eqn:lem2} to the first term above and obtain
\begin{equation*}
 \|P_f(\e^{i\theta \Tau \Delta}v)-P_f (\e^{is\Delta}v)\|_{L^2} \leq C_R \| (\e^{i\theta \Tau \Delta}-\e^{is\Delta})v\|_{L^2}.
\end{equation*}
Then \eqref{eqn:two_est} implies the first supremum is bounded by  $C_R \Tau. $ For the second term above, applying~\eqref{eqn:two_est} again together with~\eqref{eqn:lem1} gives
\begin{equation*}
\| (\e^{-i\theta \Tau \Delta}-\e^{-is\Delta}) P_f(\e^{is\Delta} v)\|_{L^2} \leq C \Tau \|P_f(\e^{is\Delta} v)\|_{H^2} \leq C_R \Tau.
\end{equation*}
Consequently, $\|{\rm I_2}\|_{L^2} \leq C_R \Tau^2$.

Finally, for $\mathrm{I}_3$, by the unitarity of $\e^{it \Delta}$, we obtain
\begin{equation*}
    \| {\mathrm I_3}\|_{L^2} \leq |\mu| \int_0^{\Tau} \| P_f(u\left( t+s \right)) -P_f(\e^{is\Delta}v) \|_{L^2}\, \d s.
\end{equation*}
By~\eqref{eqn:lem2}, we obtain $ \| {\rm I_3}\|_{L^2} \leq C_B |\mu| \Tau \sup_{0\leq s\leq \Tau} \| u(t+s) - \e^{is\Delta }u(t)\|_{L^2}. $ Now we note that
\begin{equation*}
   \|u(t+s)-\e^{is\Delta}u(t)\|_{L^2}\leq |\mu| \int_0^s\| P_f(u(t+r))\|_{L^2}\, \d r \leq |\mu| s \sup_{0\leq r\leq s}\|P_f(u(t+r)) \|_{L^2}.
\end{equation*}
 By~\eqref{eqn:lem2}, we obtain $\|u(t+s) -\e^{is\Delta} u(t)\|_{L^2} \leq C_B s$, which implies that $\|{\mathrm I_3} \|_{L^2} \leq C_B \Tau^2$.

 Combining the estimates for $\mathrm I_1$, $\mathrm I_2$, and $\mathrm I_3$, we conclude that~\eqref{eqn:G_LTE} holds uniformly for a single $\theta\in[0,1]$. The same estimate therefore holds for the averaged propagator $G_{\Tau}^{\btheta}$.
\end{proof}

Next, we estimate the dependence of $G_{\Tau}^{\theta}(v)$
on the sampling parameter and derive bounds for the centered fluctuations.

\begin{lemma}\label{lem:fluctuation}
For every $K>0$, there exist constants $C_K>0$ and $\Tau_0>0$, independent of $\Tau$, $M$, $\theta$, $\eta$ and $\btheta$, such that, for any $v\in H^2(\mathbb T^d)$ satisfying $\|v\|_{H^2}\le K$, any $0<\Tau\le \Tau_0$, and any $\theta,\eta\in[0,1]$,
\begin{equation}\label{eqn:single_fluctuation}
\|G_{\Tau}^{\theta}(v)-G_{\Tau}^{\eta}(v)\|_{L^2}
\le C_K\Tau^2|\theta-\eta|.
\end{equation}
Moreover, for $\xi_{\Tau}^{\theta}$ defined in~\eqref{eqn:error_splitting} and $\xi_{\Tau}^{\btheta}$ defined in~\eqref{eqn:average Lie}, it holds that
\begin{equation}\label{eqn:fluctuation_bounds}
\begin{aligned}
\mathbb E[\xi_{\Tau}^{\btheta}(v)]=0,~ \|\xi_{\Tau}^{\theta}(v)\|_{L^2}+\|\xi_{\Tau}^{\btheta}(v)\|_{L^2}\le C_K\Tau^2,~\mathbb E\!\left[\|\xi_{\Tau}^{\btheta}(v)\|_{L^2}^2\right]
\le C_K M^{-1}\Tau^4.
\end{aligned}
\end{equation}

\end{lemma}

\begin{proof}
    We first prove~\eqref{eqn:single_fluctuation}. Using the definition of $G_{\Tau}^{\theta}$, we have
    \begin{equation*}
    \begin{aligned}
        G_{\Tau}^{\theta} (v) - G_{\Tau}^{\eta} (v) &= \e^{i(1-\theta)\Tau \Delta } [(N_{\Tau}-I)(\e^{i\theta\Tau \Delta}v) - (N_{\Tau}-I)(\e^{i\eta\Tau \Delta}v)]\\
        &\quad + (\e^{i(1-\theta)\Tau \Delta}-\e^{i(1-\eta)\Tau \Delta })(N_{\Tau}-I) (\e^{i\eta\Tau \Delta} v).
        \end{aligned}
    \end{equation*}
By the unitarity of ${\e^{it\Delta}}$ in $L^2$,
\begin{align*}
    \|  G_{\Tau}^{\theta} (v) - G_{\Tau}^{\eta} (v)\|_{L^2} &\leq \| (N_{\Tau}-I)(\e^{i\theta\Tau \Delta}v) - (N_{\Tau}-I)(\e^{i\eta\Tau \Delta}v)\|_{L^2}\\
    &\quad + \| (\e^{i(\eta-\theta)\Tau \Delta}-I)(N_{\Tau}-I) (\e^{i\eta \Tau \Delta} v)\|_{L^2}.
\end{align*}
By~\eqref{eqn:N-Lip}, the first term satisfies
\begin{align*}
&\|(N_{\Tau}-I)(\e^{i\theta\Tau\Delta}v)
-(N_{\Tau}-I)(\e^{i\eta\Tau\Delta}v)\|_{L^2}\\
&\quad\le
C_K\Tau
\|(\e^{i\theta\Tau\Delta}-\e^{i\eta\Tau\Delta})v\|_{L^2}
\le C_K\Tau^2|\theta-\eta|\|v\|_{H^2}
\le C_K\Tau^2|\theta-\eta|.
\end{align*}
Similarly, by~\eqref{eqn:N-H2},
\begin{equation*}
 \| (\e^{i(\eta-\theta)\Tau \Delta}-1)(N_{\Tau}-I) (\e^{i\eta \Tau \Delta} v)\|_{L^2}\leq |\eta -\theta| \Tau \|(N_{\Tau}-I) (\e^{i\eta\Tau \Delta} v)\|_{H^2}\leq C_K \Tau^2 |\theta -\eta|.
\end{equation*}
Combining the above two estimates yields~\eqref{eqn:single_fluctuation}.

Now we prove~\eqref{eqn:fluctuation_bounds}. The first identity follows from $\mathbb E[\xi_{\Tau}^{\theta_m}(v)]=0$ for $1\leq m \leq M$. The second inequality follows from
\begin{equation}\label{eqn:1}
\|\xi_{\Tau}^{\btheta}(v)\|_{L^2}
\le\frac1M\sum_{m=1}^M
\|\xi_{\Tau}^{\theta_m}(v)\|_{L^2}\leq \frac{1}{M}\sum_{m=1}^M \int_0^1
\|G_{\Tau}^{\theta_m}(v)-G_{\Tau}^{\eta}(v)\|_{L^2}\,\d\eta,
\end{equation}
and~\eqref{eqn:single_fluctuation}. It remains to estimate the second moment. Expanding the square, we obtain
\begin{align*}
\mathbb E\!\left[\|\xi_{\Tau}^{\btheta}(v)\|_{L^2}^2\right]=\frac1{M^2}\sum_{m,\ell=1}^M
\mathbb E\!\left[
\operatorname{Re}\langle
\xi_{\Tau}^{\theta_m}(v),
\xi_{\Tau}^{\theta_\ell}(v)
\rangle_{L^2}\right].
\end{align*}
For $m\neq\ell$, the independence of $\theta_m$ and $\theta_\ell$ gives
\begin{align*}
\mathbb E\!\left[
\operatorname{Re}\langle
\xi_{\Tau}^{\theta_m}(v),
\xi_{\Tau}^{\theta_\ell}(v)
\rangle_{L^2}\right]=
\operatorname{Re}\left\langle
\mathbb E[\xi_{\Tau}^{\theta_m}(v)],
\mathbb E[\xi_{\Tau}^{\theta_\ell}(v)]
\right\rangle_{L^2}=0.
\end{align*}
Hence, similar to~\eqref{eqn:1}, we obtain
\begin{align*}
\mathbb E\!\left[\|\xi_{\Tau}^{\btheta}(v)\|_{L^2}^2\right]
=\frac1{M^2}\sum_{m=1}^M
\mathbb E\!\left[
\|\xi_{\Tau}^{\theta_m}(v)\|_{L^2}^2\right]\le\frac1{M^2}\sum_{m=1}^M C_K \Tau^4
\le C_K M^{-1}\Tau^4.
\end{align*}
This proves~\eqref{eqn:fluctuation_bounds} and completes the proof.
\end{proof}

\begin{remark}\label{rem:conditional}
If $V$ is $\FF_n$-measurable and $\|V\|_{H^2}\le K$ pathwise, then the independence of the current batch gives
\begin{equation*}
     \mathbb E[\xi_{\Tau}^{\btheta_n}(V)\mid\FF_n]=0,\qquad
 \mathbb E[\|\xi_{\Tau}^{\btheta_n}(V)\|_{L^2}^2\mid\FF_n]
 \le C_KM^{-1}\Tau^4.
\end{equation*}
This conditional statement will be used in the analysis.
\end{remark}

Finally, we establish the improved local consistency of
$\overline{G}_{\Tau}$. Averaging removes the leading-order quadrature defect, yielding an
$O(\Tau^3)$ local defect of the mean rLie propagator~\eqref{eqn:error_splitting} along the exact solution.

\begin{lemma}\label{lem:lte}
There exist constants $C_R>0$ and $\Tau_0>0$, independent of $\Tau$ and $\btheta$, such that, for $v =u(t)$, $0<\Tau \leq \Tau_0$, and $t+\Tau \leq T$, it holds that
 \begin{equation}\label{eqn:mean-lte}
     \| \overline{G}_{\Tau} (v) -u(t+\Tau) \|_{L^2}\leq C_R \Tau^3.
 \end{equation}
\end{lemma}

\begin{proof}
Define the two remainders as
\begin{align}
 R_e(v)={}&\int_0^{\Tau}\e^{i(\Tau-s)\Delta}
 \bigl[-i\mu P_f(u(t+s))+i\mu P_f(\e^{is\Delta}v)
              +\mu^2sP_{f^2}(\e^{is\Delta}v)\bigr]\, \d s,
 \label{eqn:Re-explicit}\\
 R_1(v)={}&\int_0^1\e^{i(1-\theta)\Tau\Delta}
 \bigl[\e^{-i\mu\Tau f(|\e^{i\theta\Tau\Delta}v|^2)}-1
          +i\mu\Tau f(|\e^{i\theta\Tau\Delta}v|^2)\notag\\
 &\hspace{41mm}+{\mu^2\Tau^2}
f(|\e^{i\theta\Tau\Delta}v|^2)^2/2\bigr]                  \e^{i\theta\Tau\Delta}v\,\d \theta.
 \label{eqn:R1-explicit}
\end{align}
By Duhamel's formula and the definition of $R_e,$ the exact solution can be written as
\begin{equation}\label{eqn:exact1}
\begin{aligned}
 u(t+\Tau)&=\e^{i\Tau\Delta}v
 -i\mu\int_0^{\Tau}\e^{i(\Tau-s)\Delta}P_f(\e^{is\Delta}v)\, \d s \\
 &\quad -\mu^2\int_0^{\Tau} s\e^{i(\Tau-s)\Delta}P_{f^2}(\e^{is\Delta}v)\,\d s+R_e(v).
\end{aligned}
\end{equation}
The numerical solver, after $s=\theta\Tau$, is
\begin{equation}\label{eqn:average1}
\begin{aligned}
\overline{G}_{\Tau}(v)&=\e^{i\Tau\Delta}v
-i\mu\int_0^{\Tau}\e^{i(\Tau-s)\Delta}
P_f(\e^{is\Delta}v)\,\d s \\
&\quad -\frac{\mu^2\Tau}{2}\int_0^{\Tau}
\e^{i(\Tau-s)\Delta}P_{f^2}(\e^{is\Delta}v)\,\d s
+R_1(v).
\end{aligned}
\end{equation}
Noting $|\e^{-iy}-1+iy+y^2/2|\le |y|^3/6$ for all $y\in \mathbb R$ and Assumption \ref{asmpt:f}, we have $\|R_1(v)\|_{L^2}\le C_R\Tau^3.$

We next estimate ${R}_e$. Applying Lemma~\ref{lem:G_LTE} with step size $s$ and $\theta=1$ yields $\|u(t+s)-N_s(\e^{is\Delta}v)\|_{L^2}\le C_Rs^2.$
Hence, by~\eqref{eqn:lem2},
\begin{equation*}
     \|P_f(u(t+s))-P_f(N_s(\e^{is\Delta}v))\|_{L^2}\le C_Rs^2.
\end{equation*}
Using $P_f(N_s(\e^{is\Delta}v))
=\e^{-i\mu s f(|\e^{is\Delta}v|^2)}
P_f(\e^{is\Delta}v), $ we obtain
\begin{equation*}
    \begin{aligned}
        \|{ R}_e (v)\|_{L^2} &\leq  |\mu| \int_0^{\Tau}  \| P_f (u(t+s)) -P_f(N_s (\e^{is\Delta} v)) \|_{L^2}\,\d s\\
        &\quad + |\mu| \int_0^{\Tau} \|\e^{-i\mu s f(|\e^{is\Delta}v|^2)} -1 +i\mu s f(|\e^{is\Delta}v|^2)\|_{L^\infty} \|P_f (\e^{is\Delta} v)\|_{L^2}\, \d s,
    \end{aligned}
\end{equation*}
where each term is bounded by $C_R \Tau^3. $ Subtracting \eqref{eqn:exact1} from \eqref{eqn:average1} gives
\begin{equation*}
\begin{aligned}
    \overline{G}_{\Tau} (v) - u(t+\Tau) = \mu^2\int_0^{\Tau}(s-\Tau/2) \e^{i(\Tau-s)\Delta}P_{f^2}(\e^{is\Delta}v)\, \d s + {R_1}(v)- { R}_e (v).
    \end{aligned}
\end{equation*}
It remains to estimate the first term. The function $f^2$ satisfies the same weighted assumptions since $(f^2)'=2ff'$ and $(f^2)''=2(f')^2+2ff''$. The argument used for $\mathrm I_2$ in~\eqref{eqn:I123} therefore gives
\begin{align*}
 &\|\e^{i(\Tau-s)\Delta}P_{f^2}(\e^{is\Delta}v)
       -\e^{i\Tau\Delta/2}P_{f^2}(\e^{i\Tau\Delta/2}v)\|_{L^2}
 \le C_R|s-\Tau/2|.
\end{align*}
The integral is consequently bounded by
$C_R\int_0^{\Tau}|s-\Tau/2|^2\, \d s=C_R\Tau^3$.
Together with the $C_R \Tau^3$ bounds for ${R}_1$ and ${ R}_{e}$, this proves~\eqref{eqn:mean-lte}.
\end{proof}

\subsection{Global convergence}
We first establish an $H^2$ bound and a first-order $L^2$
error estimate, both uniform over all realizations of the
random samples. These pathwise estimates provide the
bounds needed to apply the local fluctuation estimates
along the numerical trajectory.

\begin{theorem}\label{thm:seq_uniform}
There exist $\Tau_0 >0$ and $C_{T,R}>0$, independent of $\Tau, M$, and the realization of $\btheta_n$, such that,
\begin{equation*}
\max_{0\leq n\leq N_c} \| v_n \|_{H^2} \leq C_{T,R}\quad \text{and}\quad \max_{0\leq n \leq N_c} \| v_n - u_n\|_{L^2} \leq C_{T,R} \Tau,\quad  0< \Tau \leq \Tau_0.
\end{equation*}
\end{theorem}

\begin{proof}
Let $C_B$ be the growth constant in~\eqref{eqn:H2_growth} at $H^{s_0}$ radius $B=R+1$, and fix
$K_0=R\e^{C_BT}+1$. We prove
$\|v_j\|_{H^2}\le R(1+C_B\Tau)^j$ by induction.
Assume that it holds for all $j\leq n$. The $L^2$ stability estimate~\eqref{eqn:G-stab} and Lemma~\ref{lem:G_LTE} give
\begin{equation}\label{eqn:seq_L^2}
 \|v_{j+1}-u_{j+1}\|_{L^2}
 \le(1+C_{K_0}\Tau)\|v_j-u_j\|_{L^2}+C_R\Tau^2,\qquad 0 \leq j \leq n.
\end{equation}
Discrete Gronwall's inequality yields
$\max_{j\le n+1}\|v_j-u_j\|_{L^2}\le C_{T,K_0}\Tau$. By interpolation~\eqref{eqn:two_est},
\begin{equation*}
     \|v_n-u_n\|_{H^{s_0}} \le(C_{T,K_0}\Tau)^{1/16}(K_0+R)^{15/16}\le 1,
\end{equation*}
provided that $\Tau_0$ is chosen sufficiently small. Hence $\|v_n\|_{H^{s_0}}\le B$, and Lemma~\ref{lem:H2_stab} gives
\begin{equation*}
    \|v_{n+1}\|_{H^2} \le (1+C_B\Tau)\|v_n\|_{H^2}\le R(1+C_B\Tau)^{n+1},
\end{equation*}
and closes the induction. The same error recurrence proves the second estimate after the induction is complete.
\end{proof}

The pathwise estimate does not exploit cancellation of the centered fluctuations. To obtain the sharper stochastic error bound, we use the following maximal inequality for martingale difference sequences in Hilbert spaces. See \cite[Proposition~2.2 and Remark~2.5]{MR4439991} for a proof.

\begin{lemma}\label{lem:martingale-p}
Let $H$ be a Hilbert space, $2\le p<\infty$, and let $(d_\ell)_{\ell=1}^{R_1}$ be a martingale difference sequence in $L^p(\Omega;H)$. Then
\begin{equation}\label{eqn:martingale-p}
 \Big\|\max_{0\le r\le R_1}\big\|\sum_{\ell=1}^r d_\ell\big\|_H \Big\|_{L^p(\Omega)} \le 2\sqrt{p-1} \Big(\sum_{\ell=1}^{R_1} \|d_\ell\|_{L^p(\Omega;H)}^2\Big)^{1/2}.
\end{equation}
\end{lemma}

We can now combine the third-order local defect of
$\overline{G}_{\Tau}$ with the martingale structure of the
sampling fluctuations to obtain the main convergence result.

\begin{theorem}\label{thm:sequential-convergence}
There exist constants $\Tau_0>0$ and $C_{T,R}>0$, independent of $M$ and $p$, such that for every $2\leq p <\infty$,
\begin{align*}
    \big\|\max_{0\leq n\le N_c}\|v_n-u_n\|_{L^2}\big\|_{L^p(\Omega)}
    \le C_{T,R}\big(\Tau^2+\sqrt{{p}/{M}}\Tau^{3/2}\big),\qquad 0<\Tau\le\Tau_0.
\end{align*}
\end{theorem}

\begin{proof}
By Theorem~\ref{thm:seq_uniform}, we have the pathwise uniform bound $\max_{0\leq n\leq N_c}\|v_n\|_{H^2}\leq C_{T,R}.$
Let $e_n=v_n-u_n$. Subtracting the exact step yields
\begin{equation*}
\begin{aligned}
e_{n+1}=\e^{i\Tau\Delta}e_n+\xi_{\Tau}^{\btheta_n}(v_n)+(\overline G_{\Tau}(u_n)-u_{n+1})+(\overline G_{\Tau}(v_n)-\overline G_{\Tau}(u_n)-\e^{i\Tau\Delta}e_n).
\end{aligned}
\end{equation*}
We define the process $\mathcal M_n=\sum_{j=0}^{n-1}\e^{-iT_{j+1}\Delta}\xi_{\Tau}^{\btheta_j}(v_j)$ with $\mathcal M_0 = 0$. By Remark~\ref{rem:conditional}, $\mathcal M_n$ is a martingale with respect to the filtration~$\FF_n$. Iterating the error identity, multiplying by $\e^{-iT_n\Delta}$, and using the nonlinear remainder estimate~\eqref{eqn:G-nonlinear-Lip}, we obtain
\begin{equation*}
    \|e_n\|_{L^2}\le \|\mathcal M_n\|_{L^2}+C\Tau\sum_{j=0}^{n-1}\|e_j\|_{L^2}+CT\Tau^2.
\end{equation*}
Hence, discrete Gronwall's inequality yields the pathwise bound
\begin{equation}\label{eqn:gronwall}
    \max_{0\leq n\le N_c}\|e_n\|_{L^2}
    \le C_{T,R}\big(\max_{0\leq n\le N_c}\|\mathcal M_n\|_{L^2}+\Tau^2\big).
\end{equation}

{
To estimate the martingale term in $L^p(\Omega),$ we expose each sample separately using~\eqref{eqn:subfiltration}. For $0\leq j <N_c$ and $1\leq m \leq M$, we define martingale differences~$d_{j,m}=\e^{-iT_{j+1}\Delta}\xi_{\Tau}^{\theta_{j,m}}(v_j)/M$.  Theorem~\ref{thm:seq_uniform} and the estimate for~$\xi_{\Tau}^{\theta}$ in~\eqref{eqn:fluctuation_bounds} imply $  \|d_{j,m}\|_{L^p(\Omega;L^2)}\le C_{T,R}{\Tau^2}/{M}.$ The batch endpoints of the resulting martingale with $N_cM$ differences are precisely $\mathcal M_n$, i.e., $\sum_{j=0}^{n-1} \sum_{m=1}^{M} d_{j,m} =  \mathcal M_n.$ Hence, we apply Lemma~\ref{lem:martingale-p} to
$H=L^2(\mathbb T^d;\mathbb C)$ and obtain
\begin{equation*}
    \Big\|\max_{0\leq n \leq N_c}\|\mathcal M_n\|_{L^2}\Big\|_{L^p(\Omega)}
    \le C\sqrt p\big(N_cM{\Tau^4}/{M^2}\big)^{1/2}
    \le C_{T,R}\sqrt{{p}/{M}}\Tau^{3/2},
\end{equation*}
where $N_c \Tau = T$. Inserting this estimate into~\eqref{eqn:gronwall} yields the desired result.
}
\end{proof}

Taking $p=2$ gives a maximal mean-square error estimate.
The dependence on $p$ also yields the following
high-probability bound.

\begin{corollary}\label{cor:sequential-high-probability}
There exist constants $\Tau_0>0$ and $C_{T,R}>0$, independent of
$\Tau$, $M$, and $\delta$, such that, for every fixed admissible
$0<\Tau\le\Tau_0$, every $M\in\mathbb N$, and every
$\delta\in(0,1)$,
\begin{equation*}
\max_{0\leq n\leq N_c}\|v_n-u_n\|_{L^2}\leq C_{T,R}\Big( \Tau^2 +\sqrt{{\log(2/\delta)}/{M}}\,\Tau^{3/2} \Big),
\end{equation*}
with probability at least $1-\delta$.
\end{corollary}

\begin{proof}
Let $Z=\max_{0\leq n\leq N_c}\|v_n-u_n\|_{L^2}$ and $p=\max\{2,\log(1/\delta)\}.$
Theorem~\ref{thm:sequential-convergence} yields
\begin{equation*}
\|Z\|_{L^p(\Omega)}\leq C_{T,R}
(\Tau^2+\sqrt{{p}/{M}}\,\Tau^{3/2}).
\end{equation*}
Markov's inequality applied to $Z^p$ gives $    \mathbb P\!\left(Z>\e\|Z\|_{L^p(\Omega)}\right)\leq \e^{-p} \leq\delta, $ and the desired result follows.
\end{proof}

\begin{remark}
Even with a single sample per time step ($M=1$), the randomized
method achieves a global convergence order of $3/2$ at any fixed
confidence level, compared with the first-order convergence of
its deterministic counterpart with $\theta=0$.
This improvement is obtained under the same $H^2$ regularity
assumption on the exact solution, without requiring additional
solution regularity.
The half-order gain is consistent with the error cancellation
mechanism underlying randomized quadrature and time integration.
For related randomized methods, see, e.g.,
\cite{KruseWu:2017,EisenmannKovacsKruseLarsson:2019}
for time-stepping methods for differential equations
with time-irregular coefficients, and
\cite{HofmanovaKnollerSchratz:2020}
for randomized exponential integrators for modulated NLS.
\end{remark}

\section{The randomized time-splitting parareal algorithm}
\label{sec:randPara}
In this section, we introduce a parareal algorithm based on
a randomized time-splitting method and analyze its convergence.
We employ $F_{\Tau}$ as the fine propagator and the MC-rLie solver $G_{\Tau}^{\btheta_n}$ as the coarse propagator.
Throughout this section, we assume that
Assumptions~\ref{asmpt:u} and~\ref{asmpt:f} hold.

\subsection{Algorithm description}

We initialize the parareal iteration by
\begin{equation}\label{eqn:parareal-initialization}
    U_0^0=u_0,\quad U_{n+1}^0=G_{\Tau}^{\btheta_n}(U_n^0),\quad 0\leq n<N_c.
\end{equation}
Thus, $U_n^0=v_n$, where $v_n$ is defined in~\eqref{eqn:seq_rLie}. The randomized time-splitting parareal iteration is given by
\begin{equation}\label{eqn:parareal}
    U_{n+1}^{k+1}=G_{\Tau}^{\btheta_n}(U_n^{k+1})+F_{\Tau}(U_n^k)-G_{\Tau}^{\btheta_n}(U_n^k),
    \quad 0\leq n<N_c,\quad k\geq0,
\end{equation}
with $U_0^k=u_0$ for all $k\geq0$. For each time interval $[T_n,T_{n+1}]$, the random batch $\btheta_n$ is sampled once before initialization and reused throughout all parareal iterations. In particular, the two coarse evaluations in~\eqref{eqn:parareal} use the same random batch.

At each iteration $k$, the fine propagations $F_{\Tau}(U_n^k)$, $0\leq n<N_c$, can be computed in parallel across the $N_c$ time intervals. The updates $U_{n+1}^{k+1}$ are then computed sequentially in $n$. Moreover, each evaluation of $G_{\Tau}^{\btheta_n}$ can itself be parallelized over the $M$ random samples. The method therefore admits two levels of parallelism: across time intervals for the fine propagator and across random samples for the coarse propagator. To avoid redundant coarse evaluations, we store $g_n^k=G_{\Tau}^{\btheta_n}(U_n^k)$ for use in the subsequent parareal update. The complete procedure is summarized in Algorithm~\ref{alg:randomized-parareal}.

\begin{algorithm}[htbp]
\caption{Randomized time-splitting parareal algorithm}\label{alg:randomized-parareal}
\begin{algorithmic}[1]
\Require Initial value $u_0$, coarse time step $\Tau$, number of coarse intervals $N_c$, sample size $M$, and maximum iteration count $K_{\rm it}$.
\State Sample and store $\theta_{n,m}\overset{\mathrm{i.i.d.}}{\sim}U(0,1)$ for $0\leq n<N_c$, $1\leq m\leq M$.
Set $U_0^k=u_0$ for $0\leq k\leq K_{\rm it}$.
\For{$n=0,\ldots,N_c-1$}
    \ForAll{$m=1,\ldots,M$ \textbf{in parallel}}
        \State $g_{n,m}^0=G_{\Tau}^{\theta_{n,m}}(U_n^0)$.
    \EndFor
    \State $g_n^0=M^{-1}\sum_{m=1}^M g_{n,m}^0$; \quad $U_{n+1}^0=g_n^0$.
\EndFor
\For{$k=0,\ldots,K_{\rm it}-1$}
    \ForAll{$n=0,\ldots,N_c-1$ \textbf{in parallel}}
        \State $C_n^k=F_{\Tau}(U_n^k)-g_n^k$.
    \EndFor
    \For{$n=0,\ldots,N_c-1$}
        \ForAll{$m=1,\ldots,M$ \textbf{in parallel}}
            \State $g_{n,m}^{k+1}=G_{\Tau}^{\theta_{n,m}}(U_n^{k+1})$.
        \EndFor
        \State $g_n^{k+1}=M^{-1}\sum_{m=1}^M g_{n,m}^{k+1}$; \quad $U_{n+1}^{k+1}=g_n^{k+1}+C_n^k$.
    \EndFor
\EndFor
\end{algorithmic}
\end{algorithm}

The randomized time-splitting parareal retains the finite convergence property, as in the classical parareal algorithm~\cite{LionsJacquesMaday:2001,GanderVandewalle:2007}, i.e., $U_n^k = u_n$ if $k\geq n. $ Moreover, $U_n^k$ is $\FF_n$-measurable since at time $T_{n+1}$ the iteration only uses inputs at time $T_n$ and the batch $\btheta_n$.

\subsection{Uniform bounds for parareal solutions}
In the rest of this section, we take $F_{\Tau}$ to be the exact propagator. Since the fine propagator is applied to the parareal iterates rather than only to the exact solution values $u_n$, we first establish its local well-posedness and uniform estimates on bounded subsets of $H^2(\mathbb T^d)$.

\begin{lemma}\label{lem:local-exact-flow}
    For every $K\geq 1$, there exist $\Tau_0 \in (0,1]$ and $C_K>0$ such that, for every $v\in H^2 (\mathbb T^d)$ with $\|v\|_{H^2}\leq K$, the exact flow $F_{s} (v)$ exists uniquely in $C([0,\Tau_0];H^2 (\mathbb T^d))$ and satisfies
    \begin{equation}\label{eqn:lem3.1_1}
        \|F_{s}(v)\|_{H^2} \leq 2K,\qquad \| F_s (v) -\e^{is\Delta} v\|_{H^2} \leq C_K s \| v\|_{H^2},\qquad  0\leq s\leq \Tau_0.
    \end{equation}
If $\|w\|_{H^2} \leq K$, then for $0\leq s\leq \Tau_0,$
\begin{equation}\label{eqn:lem3.1_2}
\begin{aligned}
    \| F_s (v) -F_s(w)\|_{L^2} &\leq (1+C_K s) \|v-w\|_{L^2},\\
 \|F_s(v)-F_s(w)-\e^{is\Delta}(v-w)\|_{L^2}&\leq C_Ks\|v-w\|_{L^2}.
    \end{aligned}
    \end{equation}
Moreover, if $\|v\|_{H^{s_0}}\leq L$, there exists $\tau_{K,L}\in (0,\Tau_0]$ such that, for $0\leq s \leq \tau_{K,L},$
\begin{equation}\label{eqn:lem3.1_4}
    \| F_s (v) \|_{H^{s_0}} \leq L+1,~\| F_s (v)\|_{H^2} \leq (1+C_L s )\|v\|_{H^2},~\|F_s (v) -\e^{is\Delta} v\|_{H^2} \leq C_L s\|v\|_{H^2},
\end{equation}
where $C_L$ is independent of $K$.
\end{lemma}

\begin{proof}
By the standard contraction mapping argument applied to the Duhamel formulation on an $H^2$-bounded subset of $C([0,\Tau_0];L^2(\mathbb{T}^d))$, equipped with the $C([0,\Tau_0];L^2(\mathbb{T}^d))$ metric (cf.\ the proof of \cite[Proposition~4.3.3]{CazenaveHaraux:1998}), estimates \eqref{eqn:lem1}--\eqref{eqn:lem2} yield a unique local solution for some $\Tau_0\in(0,1]$ depending only on $K$. The Duhamel formula and \eqref{eqn:lem1} further imply that $F_s(v)\in C([0,\Tau_0];H^2(\mathbb{T}^d))$, with
$$\sup_{0\leq s\leq\Tau_0}\|F_s(v)\|_{H^2}
\leq 2K.$$
The second estimate in~\eqref{eqn:lem3.1_1} follows from Duhamel's formula, the stability estimate~\eqref{eqn:lem1}, and Gronwall's inequality,
    \begin{equation*}
        \| F_s (v) - \e^{is\Delta}v\|_{H^2} \leq |\mu|\int_0^s \|P_f (F_r(v))\|_{H^2}\, \d r \leq C_K \int_0^s \| F_r (v)\|_{H^2}\, \d r\leq C_K s \|v\|_{H^2}.
    \end{equation*}
 The same proof strategy gives~\eqref{eqn:lem3.1_2}.

 Now, it remains to prove~\eqref{eqn:lem3.1_4}. Since $s_0\leq 2$,~\eqref{eqn:lem3.1_1} implies
 \begin{equation*}
     \|F_s(v)\|_{H^{s_0}}\leq \|\e^{is\Delta} v\|_{H^{s_0}} + \| F_s(v)-\e^{is\Delta} v\|_{H^{s_0}} \leq L + C_K s\|v\|_{H^2} \leq L+ C_K Ks.
 \end{equation*}
 The first estimate in~\eqref{eqn:lem3.1_4} follows if $\tau_{K,L}$ is chosen sufficiently small. The Sobolev embedding gives
 $\sup_{0\leq r \leq \tau_{K,L}}\|F_{r}(v)\|_{L^\infty} \leq C_L. $ By Duhamel's formula and stability estimate~\eqref{eqn:lem1}, we obtain
 \begin{equation*}
     \|F_s(v)\|_{H^2}\leq \|v\|_{H^2} + |\mu|\int_0^s\|P_f(F_r(v))\|_{H^2}\,\d r \leq \|v\|_{H^2} + C_L \int_0^s\|F_r(v)\|_{H^2}\,\d r.
 \end{equation*}
 The second estimate follows from Gronwall's inequality. Finally,
 \begin{equation*}
     \|F_s (v) -\e^{is\Delta} v\|_{H^2} \leq C_L \int_0^s\|F_r (v)\|_{H^2}\, \d r \leq C_L s\|v\|_{H^2},
 \end{equation*}
 and the third estimate follows.
\end{proof}

Now, we are ready to establish the uniform bound of the parareal solution~\eqref{eqn:parareal}. The proof strategy is similar to the proof for Theorem~\ref{thm:seq_uniform}.
\begin{theorem}\label{thm:parareal-bounds}
    There exist $\Tau_0>0$ and $C_{T,R}>0$, independent of $M,k,$ and the realization of $\btheta_n, $ such that,
    \begin{equation}\label{eqn:parareal-H2}
        \sup_{k\geq 0}\max_{0\leq n \leq N_c} \| U_n^k\|_{H^2} \leq C_{T,R},\qquad \sup_{k\geq 0} \max_{0\leq n \leq N_c}\|U_n^k -u_n\|_{L^2} \leq C_{T,R} \Tau,\qquad 0< \Tau \leq \Tau_0.
    \end{equation}
\end{theorem}

\begin{proof}
We argue by induction on the time level. Set $B=R+1$, and let $C_B$ dominate the growth constants in~\eqref{eqn:H2_growth} and~\eqref{eqn:lem3.1_4} for inputs of $H^{s_0}$ norm at most $B$, as well as the constant in
\begin{equation}\label{eqn:para1}
    \| (G_{\Tau}^{\btheta}-\e^{i\Tau \Delta})(v) \|_{H^2}\leq C_B \Tau \|v\|_{H^2},\qquad \|v\|_{H^{s_0}}\leq B,
\end{equation}
which follows from~\eqref{eqn:N-H2}. Now we fix $K_0 = R\e^{3C_B T}+1$, and require $\Tau \leq \tau_{K_0,B}$ from Lemma~\ref{lem:local-exact-flow}. Note that these constants are independent of the iteration count and the samples.
We next prove
\begin{equation}\label{eqn:Ujk-bound}
\max_{0\leq k \leq N_c}\| U_j^k\|_{H^2} \leq R(1+3C_B \Tau)^j. \end{equation}
The case $k=0$ holds from Theorem~\ref{thm:seq_uniform} and $j=0$ holds from $U_0^k=u_0$. Assume that it holds for all $j \leq n$. Then for $\|v\|_{H^2},\|w\|_{H^2} \leq K_0, $ \eqref{eqn:G-nonlinear-Lip} and~\eqref{eqn:lem3.1_2} give
\begin{equation}\label{eqn:para2}
    \| (F_{\Tau} - G_{\Tau}^{\btheta}) (v) - (F_{\Tau} -G_{\Tau}^{\btheta}) (w)\|_{L^2}\leq C_{K_0} \Tau \| v-w\|_{L^2},
\end{equation}
where the identical linear parts cancel. Subtracting the exact solution from the parareal solution and applying~\eqref{eqn:G-stab} and~\eqref{eqn:para2} give, for $j<n,$
\begin{equation*}
\begin{aligned}
    \| U_{j+1}^{k+1} -u_{j+1}\|_{L^2}&\leq \|G_{\Tau}^{\btheta_j}(U_j^{k+1}) -G_{\Tau}^{\btheta_j} (u_j)\|_{L^2}  + \| (F_{\Tau} - G_{\Tau}^{\btheta_j}) (U_j^k) - (F_{\Tau} -G^{\btheta_j}_{\Tau}) (u_j)\|_{L^2}\\
    & \leq (1+C_{K_0} \Tau)\|U_j^{k+1} -u_j\|_{L^2} +C_{K_0}\Tau \|U_j^k -u_j \|_{L^2}.
    \end{aligned}
\end{equation*}
Thus, let $e_j = \max_{0\leq k\leq N_c} \| U_j^k - u_j\|_{L^2}$. Combined with the initial estimate~\eqref{eqn:seq_L^2},
\begin{equation*}
   \| U_{j+1}^{0} -u_{j+1}\|_{L^2}\leq (1+C_{K_0}\Tau) \|U_j^0 -u_j\|_{L^2} + C_R \Tau^2,
\end{equation*}
we obtain $e_{j+1} \leq (1+2C_{K_0} \Tau )e_j + C_R \Tau^2$ with $e_0 =0$. Discrete Gronwall's inequality yields $\max_{j\leq n} e_j \leq C_{T,K_0} \Tau. $ By~\eqref{eqn:two_est}, for sufficiently small $\Tau_0$, we have
\begin{equation*}
    \max_{0\leq k\leq N_c}\|U_n^k-u_n\|_{H^{s_0}}
    \leq(C_{T,K_0}\Tau)^{1/16}(K_0+R)^{15/16}\leq1,
\end{equation*}
Hence $\max_{0\leq k\leq N_c} \|U_n^k\|_{H^{s_0}} \leq B=R+1. $ To show the $H^2$ bound, we rewrite~\eqref{eqn:parareal} as
\begin{align*}
U_{n+1}^{k+1}=\e^{i\Tau\Delta}U_n^{k+1}
    +(G_{\Tau}^{\btheta_n}-\e^{i\Tau\Delta})(U_n^{k+1})+(F_{\Tau}-\e^{i\Tau\Delta})(U_n^k)
    -(G_{\Tau}^{\btheta_n}-\e^{i\Tau\Delta})(U_n^k).
\end{align*}
Then the unitarity of $\e^{it\Delta}$,~\eqref{eqn:para1} and~\eqref{eqn:lem3.1_4} imply
\begin{equation*}
\begin{aligned}
\|U_{n+1}^{k+1}\|_{H^2}\leq(1+C_B\Tau)\|U_n^{k+1}\|_{H^2}+2C_B\Tau\|U_n^k\|_{H^2}\leq (1+3C_B \Tau)\max_{0\leq j\leq N_c} \|U_n^j\|_{H^2},
    \end{aligned}
\end{equation*}
which shows \eqref{eqn:Ujk-bound}. Then $\|U_n^k \|_{H^2}\leq R \e^{3C_B T}$ holds uniformly for ${0\leq n,k\leq N_c}$. The finite convergence property extends this estimate to $k>N_c$ and the first estimate in~\eqref{eqn:parareal-H2} follows. The same error recurrence proves the second estimate after the induction is complete.
\end{proof}

\subsection{Convergence analysis}
We now turn to the convergence analysis of the parareal
iteration. Define the mean defect by $D_{\Tau} (v) = F_{\Tau}(v) - \overline{G}_{\Tau} (v).$ The local estimate~\eqref{eqn:mean-lte} controls $D_{\Tau}$ along the exact solution. The parareal iteration additionally requires a bound for $D_{\Tau}(v)-D_{\Tau}(w)$.

\begin{lemma}\label{lem:nonlinear-derivative-holder}
For every $L>0$, the real derivative of $P_f:\mathbb C\simeq\mathbb R^2\to\mathbb C$ satisfies
\begin{equation}\label{eqn:nonlinear-derivative-holder}
    \|DP_f(z)-DP_f(w)\|_{\mathcal L(\mathbb R^2)}
    \leq C_L|z-w|^{2\sigma},\qquad |z|,|w|\leq L.
\end{equation}
\end{lemma}

\begin{proof}
Regarding $P_f$ as a mapping on $\mathbb R^2$, for $z\neq0$, a direct differentiation gives
\begin{equation}\label{eqn:DPf-detailed}
    DP_f(z)h=f(|z|^2)h+2f'(|z|^2)\operatorname{Re}(\overline zh)\,z.
\end{equation}
At $z=0$, we have $D P_f (0) = f(0)I. $ By Assumption~\ref{asmpt:f}, we derive
\begin{equation}\label{eqn:f,D}
    |f(|z|^2)-f(0)|+\|DP_f(z)-f(0)I\|_{\mathcal L(\mathbb R^2)}
    \leq C_L|z|^{2\sigma}.
\end{equation}
Moreover, differentiating \eqref{eqn:DPf-detailed} gives
\begin{equation}\label{eqn:D^2 f}
    \|D^2P_f(z)\|_{\mathcal L^2 (\mathbb R^2; \mathbb R^2)}\leq C\bigl(|f'(|z|^2)||z|+|f''(|z|^2)||z|^3\bigr)
    \leq C_L|z|^{2\sigma-1}.
\end{equation}

Set $r=|z-w|$ and the case $r=0$ is trivial. We consider two cases. First, suppose that $\min\{|z|,|w|\} \leq 2r$, it follows that $|z|,|w|\leq 3r$. Using~\eqref{eqn:f,D} and inserting $DP_f (0) = f(0)I$, we obtain
\begin{equation*}
\begin{aligned}
    \|DP_f(z)-DP_f(w)\|_{\mathcal L (\mathbb R^2)}&\le \|DP_f(z)-f(0)I\|_{\mathcal L (\mathbb R^2)} + \|DP_f(w)-f(0)I\|_{\mathcal L (\mathbb R^2)}\\
    &\le  C_L\bigl(|z|^{2\sigma}+|w|^{2\sigma}\bigr) \le C_L r^{2\sigma}.
\end{aligned}
\end{equation*}
Second, suppose that $\min\{|z|,|w|\} > 2r$. Define $\gamma(\lambda)= w+ \lambda(z-w)$. Then $|\gamma(\lambda)|\geq|w|-\lambda|z-w|>r$ when $\lambda \in [0,1]. $ The fundamental theorem of calculus gives
\begin{equation*}
DP_f(z)-DP_f(w) =\int_0^1 D^2P_f\bigl(\gamma (\lambda)\bigr)(z-w)\,\d\lambda.
\end{equation*}
Using~\eqref{eqn:D^2 f} and $2\sigma -1 \leq 0$, we obtain
\begin{equation*}
 \|DP_f(z)-DP_f(w)\|_{\mathcal L(\mathbb R^2)}\le C_Lr \int_0^1 |\gamma(\lambda)|^{2\sigma-1}\,\d\lambda\leq C_L r^{2\sigma}= C_L |z-w|^{2\sigma}.
\end{equation*}
Combining the two cases proves \eqref{eqn:nonlinear-derivative-holder}.
\end{proof}

The H\"older estimate allows us to quantify
the cancellation in the difference of two mean defects.
Combined with the local estimates for the exact and
nonlinear flows, it yields the following refined
Lipschitz bound.

\begin{lemma}\label{lem:mean-defect-Lip}
For every $K\geq1$, there exist constants $C_K>0$ and $\Tau_K>0$ such that, for all $v,w\in H^2(\mathbb T^d)$ satisfying $\|v\|_{H^2},\|w\|_{H^2}\leq K$, it holds that
\begin{equation}\label{eqn:mean-defect-Lip}
    \|D_{\Tau}(v)-D_{\Tau}(w)\|_{L^2}
    \leq C_K\Tau^{1+\min \{1,(4-d/2)\sigma\}}\|v-w\|_{L^2},\qquad 0<\Tau\leq\Tau_K.
\end{equation}
\end{lemma}

\begin{proof}
Starting from~\eqref{eqn:error_splitting} and using
\begin{equation*}
\begin{aligned}
    \overline{G}_{\Tau} (v) &= \e^{i\Tau \Delta}v + \int_0^1 \e^{i(1-\theta)\Tau \Delta}(N_{\Tau}-I) (\e^{i\theta \Tau \Delta}v)\, \d \theta\\
    &  =\e^{i\Tau\Delta}v - \frac{i\mu}{\Tau} \int_0^{\Tau}\int_0^{\Tau} \e^{i(\Tau-s)\Delta}P_f\bigl(N_r(\e^{is\Delta}v)\bigr) \,\d r\,\d s.
    \end{aligned}
\end{equation*}
Together with Duhamel's formula~\eqref{eqn:duhamel}, this yields
\begin{equation}\label{eqn:DDD}
\begin{aligned}
    D_{\Tau}(v)={}&-i\mu\int_0^{\Tau}\e^{i(\Tau-s)\Delta}\big( P_f(F_s(v))-P_f\bigl(N_s(\e^{is\Delta}v)\bigr)\big) \,\d s\\
    &\quad -i\mu\int_0^{\Tau}\e^{i(\Tau-s)\Delta}\big[ P_f\bigl(N_s(\e^{is\Delta}v)\bigr) -\frac1{\Tau} \int_0^{\Tau}P_f\bigl(N_r(\e^{is\Delta}v)\bigr)   \,\d r\big]\,\d s.
\end{aligned}
\end{equation}

We first collect the estimates for $F_s (v)-N_s (\e^{is\Delta}v). $ The argument used in the proof of Lemma~\ref{lem:G_LTE}, with step size $s$ and
$\theta=1$, combined with Lemma~\ref{lem:local-exact-flow}, gives $\|F_s(v)-N_s(\e^{is\Delta}v)\|_{L^2}
    \leq C_Ks^2. $ Moreover, by~\eqref{eqn:lem3.1_1} and~\eqref{eqn:N-H2}, $  \|F_s(v)-N_s(\e^{is\Delta}v)\|_{H^2}
    \leq C_Ks.$ The Gagliardo--Nirenberg inequality~\cite{adams2003sobolev} gives
\begin{equation}\label{eqn:Lie-defect-Linf}
    \|F_s(v)-N_s(\e^{is\Delta}v)\|_{L^\infty}\leq C_Ks^{\,2-d/4}.
\end{equation}
We also need the corresponding difference estimate
\begin{equation}\label{eqn:Lie-defect-difference}
\begin{aligned}
  \|  (F_s(v)-N_s(\e^{is\Delta}v))- (F_s(w)-N_s(\e^{is\Delta}w))\|_{L^2}\leq
    C_Ks\|v-w\|_{L^2},
\end{aligned}
\end{equation}
which follows directly from~\eqref{eqn:lem3.1_2} and~\eqref{eqn:N-Lip}. We now estimate the first term in~\eqref{eqn:DDD}. For $\eta\in [0,1],$ let $\gamma_1(\eta)=F_s(w)+\eta(F_s(v)-F_s(w))$ and $\gamma_2(\eta)=N_s(\e^{is\Delta}w)+\eta (N_s(\e^{is\Delta}v)-N_s(\e^{is\Delta}w)).$ By the fundamental theorem of calculus,
\begin{align*}
& P_f(F_s(v))-P_f\bigl(N_s(\e^{is\Delta}v)\bigr)-P_f(F_s(w))+P_f\bigl(N_s(\e^{is\Delta}w)\bigr) \\
={}& \int_0^1 DP_f\bigl(\gamma_1(\eta)\bigr)\bigl(F_s(v)-F_s(w)-N_s(\e^{is\Delta}v)+N_s(\e^{is\Delta}w)\bigr)\,\d\eta \\
&+\int_0^1\bigl[DP_f\bigl(\gamma_1(\eta)\bigr)-DP_f\bigl(\gamma_2(\eta)\bigr)\bigr] \bigl(N_s(\e^{is\Delta}v)-N_s(\e^{is\Delta}w)\bigr)\,\d\eta,
\end{align*}
Hence, by~\eqref{eqn:DP_g} and~\eqref{eqn:Lie-defect-difference}, the first integral is bounded by~$C_K s\|v-w\|_{L^2}. $ For the second integral, Lemma~\ref{lem:nonlinear-derivative-holder} and~\eqref{eqn:Lie-defect-Linf} give
\begin{equation*}
\| DP_f(\gamma_1 (\eta))-DP_f(\gamma_2 (\eta ))\|_{L^\infty (\mathbb T^d; \mathcal L (\mathbb R^2))} \leq  C_K \|\gamma_1(\eta) - \gamma_2 (\eta)\|_{L^\infty}^{2\sigma}\leq  C_Ks^{(4-d/2)\sigma}.
\end{equation*}
Furthermore,~\eqref{eqn:N-Lip} and the unitarity of $\e^{is\Delta}$ imply
\begin{equation*}
    \|N_s(\e^{is\Delta}v)-N_s(\e^{is\Delta}w)\|_{L^2}
    \leq C_K\|v-w\|_{L^2}.
\end{equation*}
Consequently,
\begin{equation}\label{eqn:Lie-four-point-final}
\begin{aligned}
    &\|P_f(F_s(v))-P_f\bigl(N_s(\e^{is\Delta}v)\bigr)-P_f(F_s(w))+P_f\bigl(N_s(\e^{is\Delta}w)\bigr)\|_{L^2}\\
    &\qquad\leq C_K\bigl(s+s^{(4-d/2)\sigma}\bigr)\|v-w\|_{L^2}.
\end{aligned}
\end{equation}

It remains to estimate the second term in \eqref{eqn:DDD}. For $0\leq r,s\leq\Tau$, we define $ g_{s,r}(\rho)  =f(\rho)\bigl(\e^{-i\mu s f(\rho)}-\e^{-i\mu r f(\rho)}\bigr)$ and the function $g_{s,r}/|s-r|$ satisfies the assumptions of Lemma~\ref{lem:tame composition} uniformly with respect to $r$ and $s$. Since $|N_s (z)|=|z|$, we have $P_f (N_s (z))-P_f (N_r (z))=P_{g_{s,r}}(z). $ Applying~\eqref{eqn:lem2} to
\(g_{s,r}/|s-r|\) and using the above identity, we obtain for $\|z\|_{L^\infty},\|y\|_{L^\infty} \leq C_K$,
\begin{align*}
\|P_f(N_s(z))-P_f(N_r(z))    -P_f(N_s(y))+P_f(N_r(y))\|_{L^2}\leq C_K|s-r|\|z-y\|_{L^2}.
\end{align*}
For $s=r$, the estimate is trivial. Taking $z=\e^{is\Delta}v$, $y=\e^{is\Delta}w$, averaging in
$r\in[0,\Tau]$, and using unitarity of $\e^{it\Delta}$, we obtain
\begin{equation}\label{eqn:phase-average-Lip}
\begin{aligned}
&\big\|
P_f\bigl(N_s(\e^{is\Delta}v)\bigr)-\frac1{\Tau}\int_0^{\Tau}P_f\bigl(N_r(\e^{is\Delta}v)\bigr)\,\d r \\
    &\quad -P_f\bigl(N_s(\e^{is\Delta}w)\bigr)+\frac1{\Tau}\int_0^{\Tau}P_f\bigl(N_r(\e^{is\Delta}w)\bigr)\,\d r
    \big\|_{L^2}\\
    &\qquad\leq
    \frac{C_K}{\Tau}\int_0^{\Tau}|s-r|\,\d r\,\|v-w\|_{L^2}
    \leq C_K\Tau\|v-w\|_{L^2}.
\end{aligned}
\end{equation}

Finally, subtracting~\eqref{eqn:DDD} for $v$ and
$w$, and using~\eqref{eqn:Lie-four-point-final},
\eqref{eqn:phase-average-Lip}, and the unitarity, we obtain
\begin{align*}
\|D_{\Tau}(v)-D_{\Tau}(w)\|_{L^2}\leq C_K\int_0^{\Tau}\bigl( s+s^{(4-d/2)\sigma}+\Tau\bigr)\,\d s \|v-w\|_{L^2},
\end{align*}
and this proves~\eqref{eqn:mean-defect-Lip}.
\end{proof}

We next establish a Lipschitz estimate for the centered
fluctuation, together with conditional mean and variance
bounds for $\mathcal F_n$-measurable inputs.

\begin{lemma}\label{lem:fluctuation-difference}
For every $K\geq1$, there exists a constant $C_K>0$ such that, for all $v,w\in H^2 (\mathbb T^d)$ satisfying $\|v\|_{H^2},\|w\|_{H^2}\leq K$, it holds that
\begin{equation}\label{eqn:fluctuation-difference}
    \sup_{\theta\in[0,1]}\|\xi_{\Tau}^{\theta}(v)-\xi_{\Tau}^{\theta}(w)\|_{L^2}
    \leq C_K\Tau\|v-w\|_{L^2},\qquad 0<\Tau\leq1.
\end{equation}
Moreover, if $V,W\in H^2 (\mathbb T^d)$ are $\FF_n$-measurable and satisfy $\|V\|_{H^2},\|W\|_{H^2}\leq K$, then
\begin{align}
    \mathbb E[\xi_{\Tau}^{\btheta_n}(V)-\xi_{\Tau}^{\btheta_n}(W)\mid\FF_n]&=0,\label{eqn:fluctuation-difference-center}\\
    \mathbb E[\|\xi_{\Tau}^{\btheta_n}(V)-\xi_{\Tau}^{\btheta_n}(W)\|_{L^2}^2\mid\FF_n]
    &\leq{C_K\Tau^2}\|V-W\|_{L^2}^2/M.\label{eqn:fluctuation-difference-variance}
\end{align}
\end{lemma}

\begin{proof}
 The definition of $\xi_{\Tau}^{\theta}$~\eqref{eqn:error_splitting} gives
\begin{align*}
\xi_{\Tau}^{\theta}(v)-\xi_{\Tau}^{\theta}(w)
=(G_{\Tau}^{\theta}(v)-G_{\Tau}^{\theta}(w)-\e^{i\Tau\Delta}(v-w))
-(\overline G_{\Tau}(v)-\overline G_{\Tau}(w)-\e^{i\Tau\Delta}(v-w)).
\end{align*}
Estimate~\eqref{eqn:G-nonlinear-Lip} proves~\eqref{eqn:fluctuation-difference}. We next consider the random inputs $V$ and $W$. Since $V,W$ are $\FF_n$-measurable and the current samples are independent of $\FF_n$, the centering of $\xi_{\Tau}^{\theta}$ implies~\eqref{eqn:fluctuation-difference-center}. Expanding the squared norm in~\eqref{eqn:fluctuation-difference-variance}, the off-diagonal terms vanish as in the proof of Lemma~\ref{lem:fluctuation}. Applying~\eqref{eqn:fluctuation-difference} to the remaining $M$ terms proves~\eqref{eqn:fluctuation-difference-variance}.
\end{proof}

\begin{remark}
Fixed quadrature nodes may alias unresolved oscillations; see \cite[Section~3]{TrefethenWeideman2014}. For example, let $\phi_M(\theta)=\cos(2\pi M\theta)$ and $\theta_m=(m-1/2)/M$. Then $\int_0^1\phi_M(\theta)\,\d\theta=0,$ whereas $\sum_{m=1}^M\phi_M(\theta_m)/M=-1.$ For independent uniform nodes $\Theta_1,\ldots,\Theta_M$, the random approximation $Q_M=M^{-1}\sum_{m=1}^M\phi_M(\Theta_m)$ instead satisfies $\mathbb E [Q_M]=0,\mathbb E[|Q_M|^2]={1}/{2M},$ replacing the deterministic aliasing error by a centered fluctuation. In our method, conditional centering in~\eqref{eqn:fluctuation-difference-center} similarly enables the martingale cancellation used to establish the convergence estimate~\eqref{eqn:parareal-contraction}.
\end{remark}

We now combine the mean-defect and fluctuation estimates
to derive an error bound for parareal
iterations \eqref{eqn:parareal}. The uniform $H^2$ bound from Theorem~\ref{thm:parareal-bounds} ensures that these estimates apply on a common deterministic ball, independently of the iteration index and the samples. For $2\leq p<\infty$, define the maximal $L^p$ error by
\begin{equation}\label{eqn:parareal-error-definition}
    E_{k,p}=\big\|\max_{0\leq n\leq N_c}\|U_n^k-u_n\|_{L^2} \big\|_{L^p(\Omega)}.
\end{equation}
The following theorem quantifies the contributions
of the mean defect and the random fluctuation to
the iteration error.

\begin{theorem}\label{thm:parareal-convergence}
There exist constants $\Tau_0,C_0,C_1>0$, depending on $T,R$, but independent of $M,p$ and $k$, such that for every $2\leq p <\infty$, $k\geq 0$, and $0<\Tau\leq\Tau_0$,
\begin{equation}\label{eqn:parareal-contraction}
    E_{k+1,p}\leq
    C_1\bigl(\Tau^{\min\{1,(4-d/2)\sigma\}}+\sqrt{p\Tau/M}\bigr)E_{k,p}.
\end{equation}
Consequently,
\begin{equation}\label{eqn:parareal-Lp}
    E_{k,p}\leq
    C_0\big[C_1\bigl(\Tau^{\min\{1,(4-d/2)\sigma\}}+\sqrt{p\Tau/M}\bigr)\big]^k
    \bigl(\Tau^2+\sqrt{p/M}\,\Tau^{3/2}\bigr).
\end{equation}
\end{theorem}

\begin{proof}
We define $e_n^k=U_n^k-u_n$ and write the error equation as
\begin{equation}\label{eqn:parareal-error-identity}
\begin{aligned}
    e_{n+1}^{k+1}={}&\e^{i\Tau\Delta}e_n^{k+1}
    +(G_{\Tau}^{\btheta_n}(U_n^{k+1})-G_{\Tau}^{\btheta_n}(u_n)-\e^{i\Tau\Delta}e_n^{k+1})\\
    &+(D_{\Tau}(U_n^k)-D_{\Tau}(u_n))
    -(\xi_{\Tau}^{\btheta_n}(U_n^k)-\xi_{\Tau}^{\btheta_n}(u_n)).
\end{aligned}
\end{equation}
Define $\mathcal M_n^k=\sum_{j=0}^{n-1}\e^{-iT_{j+1}\Delta}
(\xi_{\Tau}^{\btheta_j}(U_j^k)-\xi_{\Tau}^{\btheta_j}(u_j))$ with $\mathcal M_0^k=0.$ By~\eqref{eqn:fluctuation-difference-center}, this is a martingale with respect to $\FF_n$. Theorem~\ref{thm:parareal-bounds} indicates a deterministic $H^2$ radius for all parareal solutions. Iterating~\eqref{eqn:parareal-error-identity}, multiplying by $\e^{-iT_n\Delta}$, and using~\eqref{eqn:G-nonlinear-Lip} and~\eqref{eqn:mean-defect-Lip}, we obtain
\begin{align*}
    \|e_n^{k+1}\|_{L^2}\leq{}&\|\mathcal M_n^k\|_{L^2}+C\Tau\sum_{j=0}^{n-1}\|e_j^{k+1}\|_{L^2}+C\Tau^{1+\min\{1,(4-d/2)\sigma\}}\sum_{j=0}^{n-1}\|e_j^k\|_{L^2}.
\end{align*}
Discrete Gronwall's inequality and $N_c\Tau=T$ yield
\begin{equation}\label{eqn:parareal-gronwall}
\max_{0\leq n\leq N_c}\|e_n^{k+1}\|_{L^2}\leq C_{T,R}\bigl( \max_{0\leq n\leq N_c}\|\mathcal M_n^k\|_{L^2} +\Tau^{\min\{1,(4-d/2)\sigma\}} \max_{0\leq n\leq N_c}\|e_n^k\|_{L^2}\bigr).
\end{equation}

As in the sequential proof, we expose the samples separately using~\eqref{eqn:subfiltration}. For $0\leq j<N_c$ and $1\leq m\leq M$, let $d_{j,m}^k=\e^{-iT_{j+1}\Delta}  \big(\xi_{\Tau}^{\theta_{j,m}}(U_j^k)-\xi_{\Tau}^{\theta_{j,m}}(u_j)\big)/M.$ Both inputs are $\FF_j$-measurable, so these are martingale differences with respect to the within-batch filtration. By~\eqref{eqn:fluctuation-difference},
\begin{equation*}
    \|d_{j,m}^k\|_{L^p(\Omega;L^2)} \leq{C_{T,R}\Tau}\|e_j^k\|_{L^p(\Omega;L^2)}/M\leq{C_{T,R}\Tau}E_{k,p}/M.
\end{equation*}
Applying Lemma~\ref{lem:martingale-p} to the $N_cM$ differences gives
\begin{align*}
\big\|\max_{0\leq n\leq N_c}\|\mathcal M_n^k\|_{L^2}\big\|_{L^p(\Omega)}
    \leq C_{T,R}\sqrt p\bigl(N_cM{\Tau^2}/{M^2}\bigr)^{1/2}E_{k,p}\leq C_{T,R}\sqrt{p\Tau/M}\,E_{k,p}.
\end{align*}
Taking the $L^p(\Omega)$ norm in~\eqref{eqn:parareal-gronwall} proves~\eqref{eqn:parareal-contraction}. Then Theorem~\ref{thm:sequential-convergence} yields the desired result.
\end{proof}

The explicit dependence on $p$ in
Theorem~\ref{thm:parareal-convergence} also yields
a high-probability error bound.

\begin{corollary}\label{cor:parareal-high-probability}
There exist constants $\Tau_0,C_0,C_1>0$, independent of $M,k$, and $\delta$, such that, for any $k\geq0$, $\delta\in(0,1)$ and $\Tau\in(0,\Tau_0]$, with probability at least $1-\delta$,
\begin{equation*}
\begin{aligned}
&\max_{0\leq n\leq N_c}\|U_n^k-u_n\|_{L^2} \leq C_0\big(C_1(\Tau^{\min\{1,(4-d/2)\sigma\}}+\sqrt{\Tau\log(2/\delta)/M})\big)^k\bigl(\Tau^2+\sqrt{\log(2/\delta)/M}\,\Tau^{3/2}\bigr).
\end{aligned}
\end{equation*}

\end{corollary}

\begin{proof}
For each $k$, let $Z_k=\max_{0\leq n\leq N_c}\|U_n^k-u_n\|_{L^2}$ and $p=\max\{2,\log(1/\delta)\}$. Theorem~\ref{thm:parareal-convergence} and Markov's inequality give
\begin{align*}
    \mathbb P\big( Z_k>{} \e C_0\big(C_1(\Tau^{\min\{1,(4-d/2)\sigma\}}+\sqrt{p\Tau/M})\big)^k\bigl(\Tau^2+\sqrt{p/M}\,\Tau^{3/2}\bigr) \big)
    \leq \e^{-p}\leq\delta.
\end{align*}
Since $p\leq C\log(2/\delta)$, the result follows after enlarging $C_0$ and $C_1$.
\end{proof}

\section{Numerical experiments}

In this section, we present numerical experiments for~\eqref{eqn:nls} with the three nonlinearities
\begin{equation}\label{eqn:numerical-nonlinearities}
 f(\rho)=\rho,\qquad f(\rho)=\rho^{0.26},\qquad f(\rho)=\e^\rho-1.
\end{equation}
We consider the focusing regime $\mu<0$ and take $T=5$, except for Fig.~\ref{fig:numerical-cubic-2}(a). Define
\begin{equation}\label{eqn:numerical-g}
 g(x)=\sum_{j=1}^{\infty}\frac{\sin(jx)}{j^{5/2}\log(\e+j)}\in H^2 (\mathbb{T}),
\end{equation}
whereas
$g\notin H^{2+\varepsilon}(\mathbb T)$ for any $\varepsilon>0$. Based on $g$, we consider the following three initial data:
\begin{itemize}
\item[(i)] $u_0(x)=0.9\,\e^{iq_1x}g(x);$
\item[(ii)] $u_0(x,y)=0.4\,\e^{2i(x+y)}(g(x)+g(y)+0.3g(x)g(y));$

\item[(iii)] $u_0(x,y)=0.75\,\e^{4ix}(g(x)+0.2g(y)+0.1g(x)g(y)).$
\end{itemize}
These data retain precisely $H^2$ regularity. We use Fourier collocation on $[0,2\pi)^d$, with $N_x=2^{10}$ points
when $d=1$, and $N_x=N_y=2^9$ points when $d=2$. For grid functions,
we use the discrete spatial norm $ \|w\|_{2,h}^2=({2\pi}/{N_x})^d \sum_{\boldsymbol\ell}|w_{\boldsymbol\ell}|^2.$
In all numerical experiments, we employ Strang splitting as the FP,
\begin{equation}\label{eqn:numerical-fine}
 S_{\delta t}(v)=\e^{i\delta t\Delta/2}
       N_{\delta t}(\e^{i\delta t\Delta/2}v),
 \qquad F_{\Tau,\delta t}=S_{\delta t}^{\Tau/\delta t}.
\end{equation}
The sequential reference solution is given by $u^F_{n+1}=F_{\Tau,\delta t}(u^F_n)$ with $u^F_0=u_0.$ We measure the parareal iteration error relative to this trajectory. More precisely, let
\begin{equation}\label{eqn:numerical-error}
e_n^{k,(r)}=U_n^{k,(r)}-u^F_n,\qquad \widehat E^F_k= \big(\frac{1}{R_{\rm MC}}\sum_{r=1}^{R_{\rm MC}} \big(\max_{0\leq n\leq N_c}\|e_n^{k,(r)}\|_{2,h}\big)^2 \big)^{1/2}.
\end{equation}
For the MC-rLie propagator~\eqref{eqn:average Lie}, we use $R_{\rm MC}=64$ independent realizations in one dimension and $R_{\rm MC}=16$ in two dimensions. Deterministic methods correspond to $R_{\rm MC}=1$. In panels~(b) and~(c) of all figures below, the MC-rLie curves show $\widehat E_k^F$. The shaded bands span the minimum and maximum of $\max_{0\leq n\leq N_c}\|e_n^{k,(r)}\|_{2,h}$ over MC-rLie realizations at each $k$. Within each realization, the samples $\theta_{n,m}$ are independent over $n,m$, and each interval's batch is kept fixed throughout the parareal iteration. In particular, the two coarse evaluations in~\eqref{eqn:parareal} use the same batch. In the parareal error figures, the horizontal dashed lines are the fine discretization errors, $ \varepsilon_F=\max_{0\leq n\leq N_c} \|u^F_n-u^{\rm ref}_n\|_{2,h},$ where $u^{\rm ref}_n$ is an independent Strang trajectory on the same spatial grid with a smaller time step.

In both dimensions, the CPs are MC-rLie~\eqref{eqn:arlie}, Lie splitting, Strang splitting, exponential Euler (ERK1), and the exponential Runge--Kutta method of classical order three (ERK3)~\cite{CoxMatthews2002}. Each MC-rLie coarse step averages $M$ independent rLie propagators. Unless otherwise specified, we use $M=\Tau^{-1}$. For the cubic nonlinearity, we also include the first-order low-regularity integrator of Ostermann and Schratz~\cite{OstermannSchratz:2018}, denoted by OS18:
\begin{equation}\label{eqn:numerical-OS18}
 G^{\rm OS18}_{\Tau}(v)=\e^{i\Tau\Delta}(v-i\mu\Tau v^2\varphi_1(-2i\Tau\Delta)\overline v),
 \qquad \text{with}~\varphi_1(z)={(\e^z-1)}/{z}.
\end{equation}

The convergence experiments in Table~\ref{tab:numerical-orders} and panels~(a) of Figs.~\ref{fig:numerical-cubic}, \ref{fig:numerical-fractional}, and~\ref{fig:numerical-exponential} are performed in one dimension with $T=5$, $N_x=2^{10}$, and initial data~{\rm (i)}. We set $(\mu,q_1)=(-3,2),(-2,2),(-2,4)$ for the cubic, fractional-power, and exponential nonlinearities, respectively. We use the five coarse steps $\Tau=2^{-1},2^{-2},\ldots,2^{-5}$ and $k=0,\ldots,4$. The figures use $M=\Tau^{-1}$, while the table compares $M=1$, $M=\Tau^{-1}$, and $M=N_c=T/\Tau=5\Tau^{-1}$.

The fine step in these convergence experiments is $\delta t=2^{-11}$, with the following refinements to resolve the small iteration errors. At $\Tau=2^{-5}$, we use $\delta t=2^{-13}$ for the cubic cases with $M=32,160$, the fractional-power case with $M=32$, and the exponential case with $M=160$. For the fractional-power case with $M=N_c$, we use $\delta t=2^{-13}$ at $\Tau=2^{-4}$ and $\delta t=2^{-14}$ at $\Tau=2^{-5}$. In the CP comparisons shown in panels~(b) and~(c) of Figs.~\ref{fig:numerical-cubic}, \ref{fig:numerical-exponential}, and~\ref{fig:numerical-fractional}, the fine steps are $\delta t=1/1280$ in one dimension and $\delta t=1/320$ in two dimensions. All three panels of Fig.~\ref{fig:numerical-cubic-2} use $\delta t=1/1280$.

Table~\ref{tab:numerical-orders} reports the measured convergence slopes for $k=0,\ldots,4$, with the theoretical exponents in parentheses. The slopes are obtained by least-squares fitting {$\log\widehat E^F_k$} against $\log\Tau$ over the three smallest steps, $\Tau^{-1}\in\{8,16,32\}$, with each error computed as the RMS over $64$ independent realizations. Both $M=\Tau^{-1}$ and $M=N_c$ yield higher observed rates than
$M=1$ in all three examples. Since $T$ is fixed, both averaging choices have the same theoretical exponents. Increasing $M$ may reduce the errors without increasing the fitted slopes. For the fractional-power nonlinearity, the initial slopes are slightly below the theoretical values. The limited smoothness of $f$ near zero may delay the asymptotic regime.
\vskip5pt

\begin{table}[!htbp]
\centering
\small
\setlength{\tabcolsep}{3.5pt}
\begin{tabular}{llrrrrr}
\toprule
$f(\rho)$ & $M$ & $k=0$ & $k=1$ & $k=2$ & $k=3$ & $k=4$ \\
\midrule
$\rho$
& $1$ & 1.47 (1.50) & 2.76 (2.00) & 3.70 (2.50) & 4.51 (3.00) & 5.24 (3.50) \\
& $\Tau^{-1}$ & 2.00 (2.00) & 3.53 (3.00) & 4.75 (4.00) & 5.82 (5.00) & 6.92 (6.00) \\
& $N_c$ & 2.06 (2.00) & 3.53 (3.00) & 4.79 (4.00) & 5.60 (5.00) & 6.57 (6.00) \\
\addlinespace[3pt]
$\rho^{0.26}$
& $1$ & 1.36 (1.50) & 2.19 (2.00) & 2.85 (2.50) & 3.52 (3.00) & 4.17 (3.50) \\
& $\Tau^{-1}$ & 1.90 (2.00) & 3.21 (2.91) & 4.34 (3.82) & 5.46 (4.73) & 6.56 (5.64) \\
& $N_c$ & 1.96 (2.00) & 3.16 (2.91) & 4.26 (3.82) & 5.34 (4.73) & 6.44 (5.64) \\
\addlinespace[3pt]
$\e^\rho-1$
& $1$ & 1.54 (1.50) & 2.81 (2.00) & 3.66 (2.50) & 4.48 (3.00) & 5.28 (3.50) \\
& $\Tau^{-1}$ & 1.96 (2.00) & 3.39 (3.00) & 4.56 (4.00) & 5.59 (5.00) & 6.62 (6.00) \\
& $N_c$ & 1.99 (2.00) & 3.47 (3.00) & 4.90 (4.00) & 5.69 (5.00) & 6.80 (6.00) \\
\bottomrule
\end{tabular}
\caption{Measured convergence slopes of $\widehat E_k^F$ for MC-rLie.}
\label{tab:numerical-orders}
\end{table}

\subsection{Cubic nonlinearity}
\begin{figure}[!htbp]
 \centering
 \includegraphics[width=0.85\textwidth]{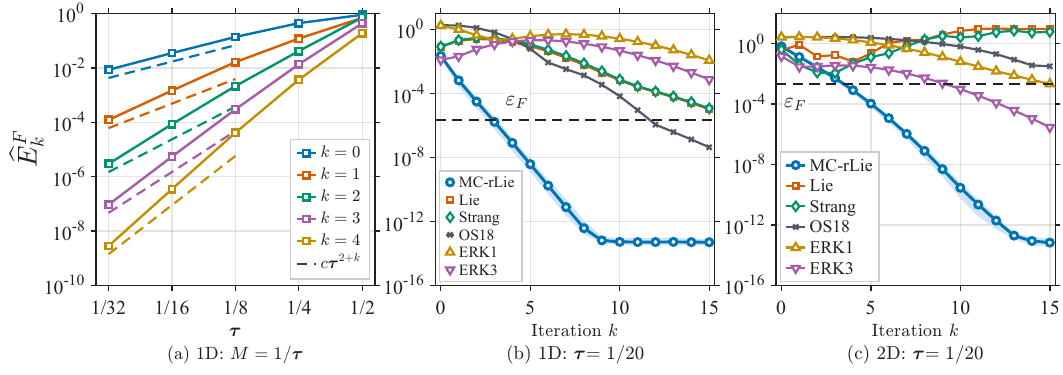}
\caption{$f(\rho)=\rho$. (a) RMS iteration errors $\widehat E_k^F$ of MC-rLie for $M=\Tau^{-1}$ and $k=0,\ldots,4$; dashed lines have slopes $2+k$. (b), (c) CP comparisons in 1D and 2D, respectively, through $k=15$. Shaded bands show MC-rLie sample ranges; horizontal dashed lines mark the fine error $\varepsilon_F$.}
 \label{fig:numerical-cubic}
\end{figure}

We take $f(\rho)=\rho$ in~\eqref{eqn:nls}. Fig.~\ref{fig:numerical-cubic}(a) presents the one-dimensional convergence results for initial data~{\rm (i)} with $q_1=2$, using $\mu=-3$ and $M=\Tau^{-1}$. The fitted slopes increase from $2.00$ at $k=0$ to $6.92$ at $k=4$, see Table~\ref{tab:numerical-orders}. The initial slope agrees closely with the predicted order $2$, whereas the slopes for $k=1,\ldots,4$ exceed the theoretical exponents $2+k$ over the fitted range.

Figs.~\ref{fig:numerical-cubic}(b),(c) compare different CPs using initial data~{\rm (i)} with $q_1=2$ in one dimension and initial data~{\rm (ii)} in two dimensions. The corresponding parameter pairs are $(\mu,\Tau)=(-3,1/20)$ and $(-3.5,1/20)$, respectively, with $M=\Tau^{-1}$ for MC-rLie. MC-rLie falls below $\varepsilon_F$ at $k=3$ in one dimension and $k=4$ in two dimensions, and remains below this level thereafter. Among the deterministic CPs, OS18 reaches this level at $k=12$ in one dimension, whereas the other deterministic methods remain above it at $k=15$. In two dimensions, ERK3 and ERK1 first fall below this level at $k=10$ and $k=15$,  respectively, while OS18, Lie splitting, and Strang splitting remain above it throughout the shown iteration range. Lie and Strang splitting exhibit slower error decay than MC-rLie in one dimension. In two dimensions, both splitting methods exhibit substantial error growth at later iterations, with errors of approximately $9.64$ and $6.17$, respectively, at $k=15$, whereas the MC-rLie error continues to decrease until it approaches the roundoff level.

\begin{figure}[!htbp]
 \centering
 \includegraphics[width=0.85\textwidth]{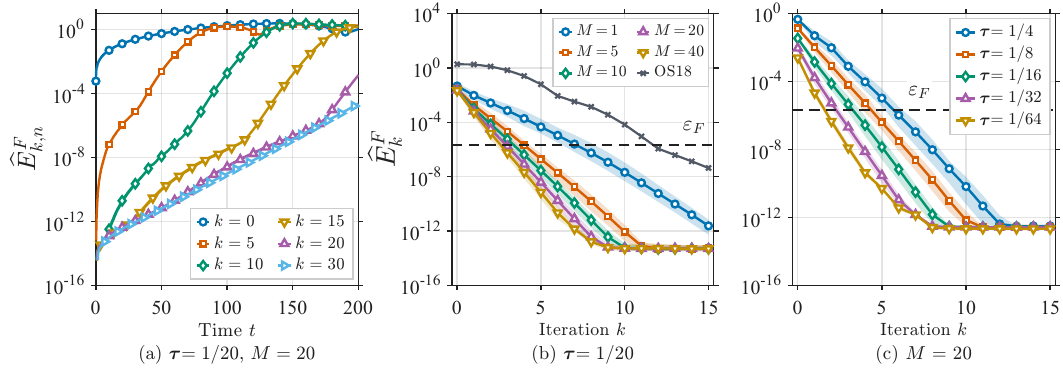}
\caption{$f(\rho)=\rho$. RMS iteration errors of MC-rLie. (a) Time evolution of $\widehat E_{k,n}^F$ with $T=200$. (b) $\widehat E_k^F$ for different $M$ at $\Tau=1/20$. (c) $\widehat E_k^F$ for different $\Tau$ at $M=20$. In (b) and (c), shaded bands show sample ranges and horizontal
dashed lines mark the fine error $\varepsilon_F$.}
 \label{fig:numerical-cubic-2}
\end{figure}

Fig.~\ref{fig:numerical-cubic-2} examines the time evolution of the error and its dependence on $M$ and $\Tau$. All three panels use initial data~{\rm (i)} with $q_1=2$, $\mu=-3$. For Fig.~\ref{fig:numerical-cubic-2}(a), we extend the final time to $T=200$ and plot the RMS error at each coarse time node $T_n=n\Tau$, $\widehat E_{k,n}^F= (\sum_{r=1}^{R_{\rm MC}}  \|e_n^{k,(r)}\|_{2,h}^2/R_{\rm MC})^{1/2}.$ At $T=200$, the errors for $k=0,5,10,15$ are of order one, whereas those for $k=20$ and $k=30$ are approximately $1.39\times10^{-3}$ and $2.31\times10^{-5}$, respectively. The mild numerical dissipation of MC-rLie may contribute to the observed stability over long times, although this possible mechanism requires further analysis.

Figs.~\ref{fig:numerical-cubic-2}(b),(c) use $T=5$ and the error $\widehat E_k^F$ defined in~\eqref{eqn:numerical-error}. At fixed $\Tau=1/20$, increasing $M$ from $1$ to $20$ reduces the number of corrections needed to fall below $\varepsilon_F$ from eight to three, compared with twelve for OS18. Increasing $M$ further to $40$ gives only a modest improvement, with the same crossing iteration $k=3$. At fixed $M=20$, reducing $\Tau$ from $1/4$ to $1/64$ reduces the number of corrections needed to fall below $\varepsilon_F$ from six to two.

\subsection{Fractional-power nonlinearity}
\begin{figure}[!htbp]
 \centering
 \includegraphics[width=0.85\textwidth]{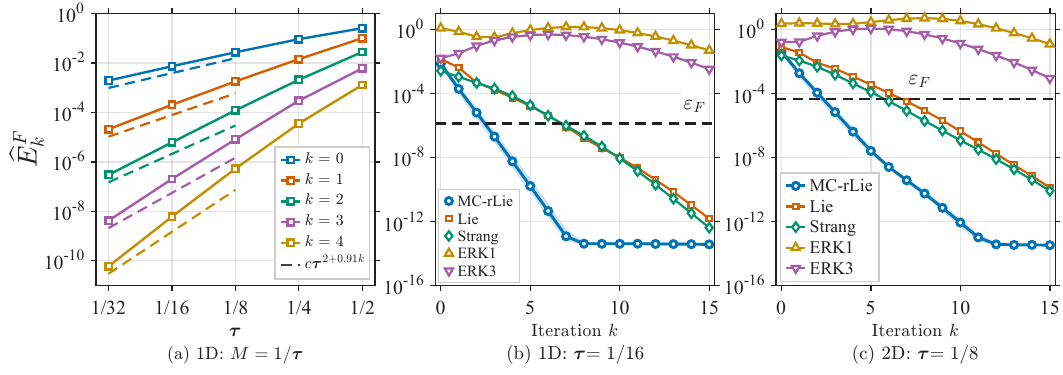}
\caption{$f(\rho)=\rho^{0.26}$. Dashed lines in (a) have slopes $2+0.91k$. Other conventions follow Fig.~\ref{fig:numerical-cubic}.}
 \label{fig:numerical-fractional}
\end{figure}

We take $f(\rho)=\rho^{0.26}$ in~\eqref{eqn:nls}. Here $\sigma=0.26$ is close to the lower threshold $1/4$ in Assumption~\ref{asmpt:f}. For Fig.~\ref{fig:numerical-fractional}(a), we use initial data~{\rm (i)} with $q_1=2$ and set $\mu=-2$ and $M=\Tau^{-1}$. Since $\min\{1,(4-1/2)\sigma\}=0.91$, the theoretical reference slopes are $2+0.91k$. The fitted slopes increase from $1.90$ at $k=0$ to $6.56$ at $k=4$, see Table~\ref{tab:numerical-orders}. The initial slope is slightly below two over the fitted range, whereas the slopes for $k=1,\ldots,4$ exceed the reference exponents $2+0.91k$.

For the comparisons in Fig.~\ref{fig:numerical-fractional}(b),(c), we use initial data~{\rm (i)} with $q_1=2$ in one dimension and initial data~{\rm (ii)} in two dimensions. The corresponding parameter pairs are $(\mu,\Tau)=(-2,1/16)$ and $(-2.5,1/8)$, respectively, with $M=\Tau^{-1}$ for MC-rLie. It shows that Strang gives a smaller iteration error at $k=0$ than MC-rLie in both dimensions. After the first correction, however, MC-rLie becomes more accurate and reaches the fine error level $\varepsilon_F$ at $k=3$ in both dimensions, remaining below it thereafter. Unlike in the cubic tests, Lie and Strang also reach this level within the displayed iteration range, although they require more corrections than MC-rLie. ERK3 exhibits an initial increase in the iteration error followed by a decrease, whereas ERK1 shows a slower overall reduction. Neither method reaches $\varepsilon_F$ within the shown iteration range in either dimension.

\subsection{Exponential nonlinearity}
\begin{figure}[!htbp]
 \centering
 \includegraphics[width=0.85\textwidth]{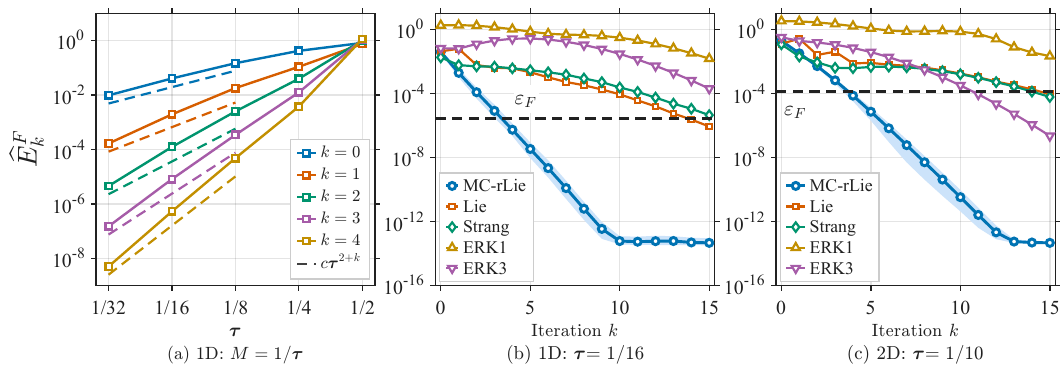}
 \caption{$f(\rho)=\e^\rho-1$. Dashed lines in (a) have slopes $2+k$. Other conventions follow Fig.~\ref{fig:numerical-cubic}.}
 \label{fig:numerical-exponential}
\end{figure}

For the one-dimensional experiment in Fig.~\ref{fig:numerical-exponential}(a), we use initial data~{\rm (i)} with $q_1=4$ and set $\mu=-2$ and $M=\Tau^{-1}$. At the largest coarse step $\Tau=1/2$, the errors for $k=0,\ldots,4$ are comparable, and additional corrections do not systematically reduce the error. The curves separate as $\Tau$ decreases and become steeper with increasing $k$. Over the fitted range, the slopes increase from $1.96$ at $k=0$ to $6.62$ at $k=4$, with the slopes for $k=1,\ldots,4$ exceeding the theoretical exponents $2+k$. See Table~\ref{tab:numerical-orders}.

For the comparisons in Figs.~\ref{fig:numerical-exponential}(b),(c), we use initial data~{\rm (i)} with $q_1=4$ in one dimension and initial data~{\rm (iii)} in two dimensions. The corresponding parameter pairs are $(\mu,\Tau)=(-2,1/16)$ and $(-1.5,1/10)$, respectively. MC-rLie reaches the fine error level $\varepsilon_F$ at $k=4$ in both dimensions and remains below it thereafter. Lie and Strang converge more slowly: both reach this level only near the end of the two-dimensional test, while only Lie reaches it within the displayed range in one dimension. ERK3 exhibits nonmonotonic convergence and remains above $\varepsilon_F$ in one dimension, but its error decreases and reaches this level before Lie and Strang in two dimensions. ERK1 remains above $\varepsilon_F$ throughout the displayed iteration range in both dimensions.

\section{Conclusion}

We have developed and analyzed a randomized time-splitting parareal method for nonlinear Schr\"odinger equations in spatial dimensions $d=1,2,3$. The proposed Monte Carlo randomized Lie splitting coarse propagator accommodates a broad class of nonlinearities, including fractional-power nonlinearities with limited smoothness. The convergence analysis requires only $H^2$ spatial regularity, with no additional regularity requirements as the parareal iteration proceeds.

Assuming an exact fine propagator and a sampling budget $M\sim\Tau^{-1}$, we establish an $O(\Tau^{2+k\alpha})$ bound for the spatial $L^2$ error, maximized over the coarse time nodes, in the $p$-th mean for every fixed $2\leq p<\infty$ and iteration index $k$, where $\alpha=\min\{1,(4-d/2)\sigma\}$. Thus, the initial coarse approximation is second-order accurate, and each correction improves the error bound by a factor of $\Tau^\alpha$. In particular, $\sigma\in[2/5,1/2]$ yields one additional order per iteration in all three spatial dimensions. These estimates rely on martingale cancellation of the centered sampling errors. Each randomized Lie splitting sample is computationally inexpensive, involving only linear Fourier propagation and an explicit pointwise nonlinear phase update. For a fixed final time, the sampling budget $M\sim\Tau^{-1}$ scales proportionally to the number of coarse time intervals, allowing the processors used for parallel fine propagation to be reused for independent sample evaluations within each coarse step. The low per-sample cost and sample-level parallelism together offer the potential to improve coarse accuracy while keeping the coarse-sweep wall-clock cost low. Numerical experiments with cubic, fractional-power, and exponential nonlinearities support the theoretical estimates and demonstrate substantial reductions in iteration counts compared with several conventional coarse propagators. Extending the analysis to inexact fine propagators and quantifying the practical parallel speedup are left for future work.

\bibliographystyle{abbrv}
\bibliography{references}

@article{Trotter1959,
  author        = {Trotter, H. F.},
  title         = {On the product of semi-groups of operators},
  journal       = {Proc. Amer. Math. Soc.},
  volume        = {10},
  number        = {4},
  pages         = {545--551},
  year          = {1959},
  doi           = {10.1090/S0002-9939-1959-0108732-6},
  url           = {https://doi.org/10.1090/S0002-9939-1959-0108732-6},
}

@book{Sulem:1999,
  author        = {Sulem, Catherine and Sulem, Pierre-Louis},
  title         = {The nonlinear {S}chr\"{o}dinger equation},
  series        = {Applied Mathematical Sciences},
  volume        = {139},
  pages         = {xvi+350},
  publisher     = {Springer-Verlag, New York},
  year          = {1999},
  note          = {Self-focusing and wave collapse},
  isbn          = {0-387-98611-1},
}

@article{Dobrev:2017,
  author        = {Dobrev, V. A. and Kolev, Tz. and Petersson, N. A. and Schroder, J. B.},
  title         = {Two-level convergence theory for multigrid reduction in time ({MGRIT})},
  journal       = {SIAM J. Sci. Comput.},
  volume        = {39},
  number        = {5},
  pages         = {S501--S527},
  year          = {2017},
  doi           = {10.1137/16M1074096},
  url           = {https://doi.org/10.1137/16M1074096},
  issn          = {1064-8275,1095-7197},
}

@article{EmmettMinion:2012,
  author        = {Emmett, Matthew and Minion, Michael L.},
  title         = {Toward an efficient parallel in time method for partial differential equations},
  journal       = {Commun. Appl. Math. Comput. Sci.},
  volume        = {7},
  number        = {1},
  pages         = {105--132},
  year          = {2012},
  doi           = {10.2140/camcos.2012.7.105},
  url           = {https://doi.org/10.2140/camcos.2012.7.105},
  issn          = {1559-3940,2157-5452},
}

@article{YangYuanZhou:2023,
  author        = {Yang, Jiang and Yuan, Zhaoming and Zhou, Zhi},
  title         = {Robust convergence of parareal algorithms with arbitrarily high-order fine
                   propagators},
  journal       = {CSIAM Trans. Appl. Math.},
  volume        = {4},
  number        = {3},
  pages         = {566--591},
  year          = {2023},
  doi           = {10.4208/csiam-am.so-2022-0025},
  url           = {https://doi.org/10.4208/csiam-am.so-2022-0025},
  issn          = {2708-0560,2708-0579},
}

@article{WuZhou:2015,
  author        = {Wu, Shu-Lin and Zhou, Tao},
  title         = {Convergence analysis for three parareal solvers},
  journal       = {SIAM J. Sci. Comput.},
  volume        = {37},
  number        = {2},
  pages         = {A970--A992},
  year          = {2015},
  doi           = {10.1137/140970756},
  url           = {https://doi.org/10.1137/140970756},
  issn          = {1064-8275,1095-7197},
}

@incollection{GanderHairer:2008,
  author        = {Gander, Martin J. and Hairer, Ernst},
  title         = {Nonlinear convergence analysis for the parareal algorithm},
  booktitle     = {Domain decomposition methods in science and engineering {XVII}},
  series        = {Lecture Notes in Computational Science and Engineering},
  volume        = {60},
  pages         = {45--56},
  publisher     = {Springer, Berlin},
  year          = {2008},
  doi           = {10.1007/978-3-540-75199-1_4},
  url           = {https://doi.org/10.1007/978-3-540-75199-1_4},
}

@article{OstermannSchratz:2018,
  author        = {Ostermann, Alexander and Schratz, Katharina},
  title         = {Low regularity exponential-type integrators for semilinear {S}chr\"{o}dinger
                   equations},
  journal       = {Found. Comput. Math.},
  volume        = {18},
  number        = {3},
  pages         = {731--755},
  year          = {2018},
  doi           = {10.1007/s10208-017-9352-1},
  url           = {https://doi.org/10.1007/s10208-017-9352-1},
  issn          = {1615-3375,1615-3383},
}

@article{LiSchratzZivcovich:2023,
  author        = {Li, Buyang and Schratz, Katharina and Zivcovich, Franco},
  title         = {A second-order low-regularity correction of {L}ie splitting for the semilinear
                   {K}lein-{G}ordon equation},
  journal       = {ESAIM Math. Model. Numer. Anal.},
  volume        = {57},
  number        = {2},
  pages         = {899--919},
  year          = {2023},
  doi           = {10.1051/m2an/2022096},
  url           = {https://doi.org/10.1051/m2an/2022096},
  issn          = {2822-7840,2804-7214},
}

@book{CazenaveHaraux:1998,
  author        = {Cazenave, Thierry and Haraux, Alain},
  title         = {An introduction to semilinear evolution equations},
  series        = {Oxford Lecture Series in Mathematics and its Applications},
  volume        = {13},
  pages         = {xiv+186},
  publisher     = {The Clarendon Press, Oxford University Press, New York},
  year          = {1998},
  note          = {Translated from the 1990 French original by Yvan Martel and revised by the
                   authors},
  isbn          = {0-19-850277-X},
}

@article{WuYao:2022,
  author        = {Wu, Yifei and Yao, Fangyan},
  title         = {A first-order {F}ourier integrator for the nonlinear {S}chr\"odinger equation on
                   {$\mathbb{T}$} without loss of regularity},
  journal       = {Math. Comp.},
  volume        = {91},
  number        = {335},
  pages         = {1213--1235},
  year          = {2022},
  doi           = {10.1090/mcom/3705},
  url           = {https://doi.org/10.1090/mcom/3705},
  issn          = {0025-5718,1088-6842},
}

@article{li2021convergence,
  author        = {Li, Yongsheng and Wu, Yifei and Yao, Fangyan},
  title         = {Convergence of an embedded exponential-type low-regularity integrators for the
                   {K}d{V} equation without loss of regularity},
  journal       = {Ann. Appl. Math.},
  volume        = {37},
  number        = {1},
  pages         = {1--21},
  year          = {2021},
  doi           = {10.4208/aam.OA-2020-0001},
  url           = {https://doi.org/10.4208/aam.OA-2020-0001},
}

@misc{LiLinWuZhou:2026,
  author        = {Li, Guanglian and Lin, Qingle and Wu, Shu-Lin and Zhou, Zhi},
  title         = {Linear convergence of {Parareal} algorithm for semilinear parabolic equations},
  year          = {2026},
  howpublished  = {arXiv preprint arXiv:2606.03516},
  doi           = {10.48550/arXiv.2606.03516},
  url           = {https://arxiv.org/abs/2606.03516},
  eprint        = {2606.03516},
  archivePrefix = {arXiv},
  primaryClass  = {math.NA},
}

@misc{LinZhou:2026,
  author        = {Lin, Qingle and Zhou, Zhi},
  title         = {Exponential low-regularity {Parareal} algorithms for nonlinear {S}chr{\"o}dinger
                   equations},
  year          = {2026},
  howpublished  = {arXiv preprint arXiv:2607.00384},
  doi           = {10.48550/arXiv.2607.00384},
  url           = {https://arxiv.org/abs/2607.00384},
  eprint        = {2607.00384},
  archivePrefix = {arXiv},
  primaryClass  = {math.NA},
}

@article{Ruprecht:2018,
  author        = {Ruprecht, Daniel},
  title         = {Wave propagation characteristics of {Parareal}},
  journal       = {Comput. Vis. Sci.},
  volume        = {19},
  number        = {1--2},
  pages         = {1--17},
  year          = {2018},
  doi           = {10.1007/s00791-018-0296-z},
  url           = {https://doi.org/10.1007/s00791-018-0296-z},
}

@article{DaiMaday:2013,
  author        = {Dai, Xiaoying and Maday, Yvon},
  title         = {Stable {Parareal} in time method for first- and second-order hyperbolic systems},
  journal       = {SIAM J. Sci. Comput.},
  volume        = {35},
  number        = {1},
  pages         = {A52--A78},
  year          = {2013},
  doi           = {10.1137/110861002},
  url           = {https://doi.org/10.1137/110861002},
}

@incollection{Bal:2005,
  author        = {Bal, Guillaume},
  title         = {On the convergence and the stability of the {Parareal} algorithm to solve
                   partial differential equations},
  booktitle     = {Domain Decomposition Methods in Science and Engineering},
  series        = {Lecture Notes in Computational Science and Engineering},
  volume        = {40},
  pages         = {425--432},
  publisher     = {Springer},
  year          = {2005},
  doi           = {10.1007/3-540-26825-1_43},
  url           = {https://doi.org/10.1007/3-540-26825-1_43},
}

@incollection{MR2235770,
  author        = {Fischer, Paul F. and Hecht, Fr\'ed\'eric and Maday, Yvon},
  title         = {A parareal in time semi-implicit approximation of the {N}avier-{S}tokes
                   equations},
  booktitle     = {Domain decomposition methods in science and engineering},
  series        = {Lecture Notes in Computational Science and Engineering},
  volume        = {40},
  pages         = {433--440},
  publisher     = {Springer, Berlin},
  year          = {2005},
  doi           = {10.1007/3-540-26825-1_44},
  url           = {https://doi.org/10.1007/3-540-26825-1_44},
  isbn          = {3-540-22523-4},
}

@article{MadaySalomonTurinici:2007,
  author        = {Maday, Yvon and Salomon, Julien and Turinici, Gabriel},
  title         = {Monotonic parareal control for quantum systems},
  journal       = {SIAM J. Numer. Anal.},
  volume        = {45},
  number        = {6},
  pages         = {2468--2482},
  year          = {2007},
  doi           = {10.1137/050647086},
  url           = {https://doi.org/10.1137/050647086},
}

@article{Samaddar:2010,
  author        = {Samaddar, D. and Newman, D. E. and S{\'a}nchez, R.},
  title         = {Parallelization in time of numerical simulations of fully-developed plasma
                   turbulence using the parareal algorithm},
  journal       = {J. Comput. Phys.},
  volume        = {229},
  number        = {18},
  pages         = {6558--6573},
  year          = {2010},
  doi           = {10.1016/j.jcp.2010.05.012},
  url           = {https://doi.org/10.1016/j.jcp.2010.05.012},
}

@article{Baffico:2002,
  author        = {Baffico, L. and Bernard, S. and Maday, Y. and Turinici, G. and Z{\'e}rah, G.},
  title         = {Parallel-in-time molecular-dynamics simulations},
  journal       = {Phys. Rev. E},
  volume        = {66},
  number        = {5},
  pages         = {057701},
  year          = {2002},
  doi           = {10.1103/PhysRevE.66.057701},
  url           = {https://doi.org/10.1103/PhysRevE.66.057701},
}

@article{WuZhouZhou:2022,
  author        = {Wu, Shu-Lin and Zhou, Tao and Zhou, Zhi},
  title         = {A uniform spectral analysis for a preconditioned all-at-once system from
                   first-order and second-order evolutionary problems},
  journal       = {SIAM J. Matrix Anal. Appl.},
  volume        = {43},
  number        = {3},
  pages         = {1331--1353},
  year          = {2022},
  doi           = {10.1137/21M145358X},
  url           = {https://doi.org/10.1137/21M145358X},
  issn          = {0895-4798,1095-7162},
}

@article{BanjaiPeterseim:2012,
  author        = {Banjai, Lehel and Peterseim, Daniel},
  title         = {Parallel multistep methods for linear evolution problems},
  journal       = {IMA J. Numer. Anal.},
  volume        = {32},
  number        = {3},
  pages         = {1217--1240},
  year          = {2012},
  doi           = {10.1093/imanum/drq040},
  url           = {https://doi.org/10.1093/imanum/drq040},
  issn          = {0272-4979,1464-3642},
}

@article{GanderWu:2019,
  author        = {Gander, Martin J. and Wu, Shu-Lin},
  title         = {Convergence analysis of a {\it periodic-like} waveform relaxation method for
                   initial-value problems via the diagonalization technique},
  journal       = {Numer. Math.},
  volume        = {143},
  number        = {2},
  pages         = {489--527},
  year          = {2019},
  doi           = {10.1007/s00211-019-01060-8},
  url           = {https://doi.org/10.1007/s00211-019-01060-8},
  issn          = {0029-599X,0945-3245},
}

@article{Minion:2015,
  author        = {Minion, M. L. and Speck, R. and Bolten, M. and Emmett, M. and Ruprecht, D.},
  title         = {Interweaving {PFASST} and parallel multigrid},
  journal       = {SIAM J. Sci. Comput.},
  volume        = {37},
  number        = {5},
  pages         = {S244--S263},
  year          = {2015},
  doi           = {10.1137/14097536X},
  url           = {https://doi.org/10.1137/14097536X},
  issn          = {1064-8275,1095-7197},
}

@article{Falgout:2014,
  author        = {Falgout, R. D. and Friedhoff, S. and Kolev, Tz. V. and MacLachlan, S. P. and
                   Schroder, J. B.},
  title         = {Parallel time integration with multigrid},
  journal       = {SIAM J. Sci. Comput.},
  volume        = {36},
  number        = {6},
  pages         = {C635--C661},
  year          = {2014},
  doi           = {10.1137/130944230},
  url           = {https://doi.org/10.1137/130944230},
  issn          = {1064-8275,1095-7197},
}

@article{GanderVandewalle:2007,
  author        = {Gander, Martin J. and Vandewalle, Stefan},
  title         = {Analysis of the parareal time-parallel time-integration method},
  journal       = {SIAM J. Sci. Comput.},
  volume        = {29},
  number        = {2},
  pages         = {556--578},
  year          = {2007},
  doi           = {10.1137/05064607X},
  url           = {https://doi.org/10.1137/05064607X},
  issn          = {1064-8275,1095-7197},
}

@article{LionsJacquesMaday:2001,
  author        = {Lions, Jacques-Louis and Maday, Yvon and Turinici, Gabriel},
  title         = {R\'esolution d'{EDP} par un sch\'ema en temps ``parar\'eel''},
  journal       = {C. R. Acad. Sci. Paris S\'er. I Math.},
  volume        = {332},
  number        = {7},
  pages         = {661--668},
  year          = {2001},
  doi           = {10.1016/S0764-4442(00)01793-6},
  url           = {https://doi.org/10.1016/S0764-4442(00)01793-6},
  issn          = {0764-4442},
}

@article{Nievergelt:1964,
  author        = {Nievergelt, J.},
  title         = {Parallel methods for integrating ordinary differential equations},
  journal       = {Comm. ACM},
  volume        = {7},
  number        = {12},
  pages         = {731--733},
  year          = {1964},
  doi           = {10.1145/355588.365137},
  url           = {https://doi.org/10.1145/355588.365137},
  issn          = {0001-0782},
}

@article{GanderWuZhou:2025,
  author        = {Gander, Martin J. and Wu, Shu-Lin and Zhou, Tao},
  title         = {Time parallelization for hyperbolic and parabolic problems},
  journal       = {Acta Numer.},
  volume        = {34},
  pages         = {385--489},
  year          = {2025},
  doi           = {10.1017/S0962492924000072},
  url           = {https://doi.org/10.1017/S0962492924000072},
  issn          = {0962-4929,1474-0508},
}

@article{dalfovo1999theory,
  author        = {Dalfovo, Franco and Giorgini, Stefano and Pitaevskii, Lev P. and Stringari,
                   Sandro},
  title         = {Theory of {Bose--Einstein} condensation in trapped gases},
  journal       = {Rev. Mod. Phys.},
  volume        = {71},
  number        = {3},
  pages         = {463--512},
  year          = {1999},
  doi           = {10.1103/RevModPhys.71.463},
  url           = {https://doi.org/10.1103/RevModPhys.71.463},
}

@article{zakharov1968stability,
  author        = {Zakharov, V. E.},
  title         = {Stability of periodic waves of finite amplitude on the surface of a deep fluid},
  journal       = {J. Appl. Mech. Tech. Phys.},
  volume        = {9},
  number        = {2},
  pages         = {190--194},
  year          = {1968},
  doi           = {10.1007/BF00913182},
  url           = {https://doi.org/10.1007/BF00913182},
}

@article{BERGE1998259,
  author        = {Berg{\'e}, Luc},
  title         = {Wave collapse in physics: principles and applications to light and plasma waves},
  journal       = {Phys. Rep.},
  volume        = {303},
  number        = {5--6},
  pages         = {259--370},
  year          = {1998},
  doi           = {10.1016/S0370-1573(97)00092-6},
  url           = {https://doi.org/10.1016/S0370-1573(97)00092-6},
}

@article{hasegawa1973transmission,
  author        = {Hasegawa, Akira and Tappert, Frederick},
  title         = {Transmission of stationary nonlinear optical pulses in dispersive dielectric
                   fibers. {I}. {Anomalous} dispersion},
  journal       = {Appl. Phys. Lett.},
  volume        = {23},
  number        = {3},
  pages         = {142--144},
  year          = {1973},
  doi           = {10.1063/1.1654836},
  url           = {https://doi.org/10.1063/1.1654836},
}

@article{Strang1968,
  author        = {Strang, Gilbert},
  title         = {On the construction and comparison of difference schemes},
  journal       = {SIAM J. Numer. Anal.},
  volume        = {5},
  number        = {3},
  pages         = {506--517},
  year          = {1968},
  doi           = {10.1137/0705041},
  url           = {https://doi.org/10.1137/0705041},
}

@article{MR2651381,
  author        = {Colliander, J. and Keel, M. and Staffilani, G. and Takaoka, H. and Tao, T.},
  title         = {Transfer of energy to high frequencies in the cubic defocusing nonlinear
                   {S}chr\"odinger equation},
  journal       = {Invent. Math.},
  volume        = {181},
  number        = {1},
  pages         = {39--113},
  year          = {2010},
  doi           = {10.1007/s00222-010-0242-2},
  url           = {https://doi.org/10.1007/s00222-010-0242-2},
  issn          = {0020-9910,1432-1297},
}

@article{MR2931275,
  author        = {Ionescu, Alexandru D. and Pausader, Benoit},
  title         = {The energy-critical defocusing {NLS} on {$\mathbb{T}^3$}},
  journal       = {Duke Math. J.},
  volume        = {161},
  number        = {8},
  pages         = {1581--1612},
  year          = {2012},
  doi           = {10.1215/00127094-1593335},
  url           = {https://doi.org/10.1215/00127094-1593335},
  issn          = {0012-7094,1547-7398},
}

@article{jakubowski1997information,
  author        = {Jakubowski, Mariusz H. and Steiglitz, Ken and Squier, Richard},
  title         = {Information transfer between solitary waves in the saturable {S}chr{\"o}dinger
                   equation},
  journal       = {Phys. Rev. E},
  volume        = {56},
  number        = {6},
  pages         = {7267--7272},
  year          = {1997},
  doi           = {10.1103/PhysRevE.56.7267},
  url           = {https://doi.org/10.1103/PhysRevE.56.7267},
}

@article{MR3708271,
  author        = {Lin, Tai-Chia and Beli\'c, Milivoj R. and Petrovi\'c, Milan S. and Hajaiej,
                   Hichem and Chen, Goong},
  title         = {The virial theorem and ground state energy estimates of nonlinear
                   {S}chr\"odinger equations in {$\mathbb{R}^2$} with square root and saturable
                   nonlinearities in nonlinear optics},
  journal       = {Calc. Var. Partial Differential Equations},
  volume        = {56},
  number        = {5},
  pages         = {147},
  year          = {2017},
  note          = {20 pp.},
  doi           = {10.1007/s00526-017-1251-4},
  url           = {https://doi.org/10.1007/s00526-017-1251-4},
  issn          = {0944-2669,1432-0835},
}

@article{MR2568809,
  author        = {Colliander, J. and Ibrahim, S. and Majdoub, M. and Masmoudi, N.},
  title         = {Energy critical {NLS} in two space dimensions},
  journal       = {J. Hyperbolic Differ. Equ.},
  volume        = {6},
  number        = {3},
  pages         = {549--575},
  year          = {2009},
  doi           = {10.1142/S0219891609001927},
  url           = {https://doi.org/10.1142/S0219891609001927},
  issn          = {0219-8916,1793-6993},
}

@article{MR4778235,
  author        = {Robert, Tristan},
  title         = {Invariant {G}ibbs measure for a {S}chr\"odinger equation with exponential
                   nonlinearity},
  journal       = {J. Funct. Anal.},
  volume        = {287},
  number        = {9},
  pages         = {110592},
  year          = {2024},
  note          = {78 pp.},
  doi           = {10.1016/j.jfa.2024.110592},
  url           = {https://doi.org/10.1016/j.jfa.2024.110592},
  issn          = {0022-1236,1096-0783},
}

@incollection{Bernis1996,
  author        = {Bernis, Francisco},
  title         = {Integral inequalities with applications to nonlinear degenerate parabolic
                   equations},
  editor        = {Angell, T. S. and Cook, L. P. and Kleinman, R. E. and Olmstead, W. E.},
  booktitle     = {Nonlinear Problems in Applied Mathematics},
  pages         = {57--65},
  publisher     = {SIAM},
  address       = {Philadelphia, PA},
  year          = {1996},
}

@article{MR4439991,
  author        = {van Neerven, Jan and Veraar, Mark},
  title         = {Maximal inequalities for stochastic convolutions and pathwise uniform
                   convergence of time discretisation schemes},
  journal       = {Stoch. Partial Differ. Equ. Anal. Comput.},
  volume        = {10},
  number        = {2},
  pages         = {516--581},
  year          = {2022},
  doi           = {10.1007/s40072-021-00204-y},
  url           = {https://doi.org/10.1007/s40072-021-00204-y},
  issn          = {2194-0401,2194-041X},
}

@book{adams2003sobolev,
  author        = {Adams, Robert A. and Fournier, John J. F.},
  title         = {Sobolev spaces},
  edition       = {Second},
  series        = {Pure and Applied Mathematics},
  volume        = {140},
  publisher     = {Elsevier/Academic Press},
  address       = {Amsterdam},
  year          = {2003},
  isbn          = {978-0-12-044143-3},
}

@article{CoxMatthews2002,
  author        = {Cox, S. M. and Matthews, P. C.},
  title         = {Exponential time differencing for stiff systems},
  journal       = {J. Comput. Phys.},
  volume        = {176},
  number        = {2},
  pages         = {430--455},
  year          = {2002},
  doi           = {10.1006/jcph.2002.6995},
  url           = {https://doi.org/10.1006/jcph.2002.6995},
}

@article{KruseWu:2017,
  author        = {Kruse, Raphael and Wu, Yue},
  title         = {Error analysis of randomized {R}unge-{K}utta methods for differential equations
                   with time-irregular coefficients},
  journal       = {Comput. Methods Appl. Math.},
  volume        = {17},
  number        = {3},
  pages         = {479--498},
  year          = {2017},
  doi           = {10.1515/cmam-2016-0048},
  url           = {https://doi.org/10.1515/cmam-2016-0048},
  issn          = {1609-4840,1609-9389},
}

@article{EisenmannKovacsKruseLarsson:2019,
  author        = {Eisenmann, Monika and Kov\'{a}cs, Mih\'{a}ly and Kruse, Raphael and Larsson,
                   Stig},
  title         = {On a randomized backward {E}uler method for nonlinear evolution equations with
                   time-irregular coefficients},
  journal       = {Found. Comput. Math.},
  volume        = {19},
  number        = {6},
  pages         = {1387--1430},
  year          = {2019},
  doi           = {10.1007/s10208-018-09412-w},
  url           = {https://doi.org/10.1007/s10208-018-09412-w},
  issn          = {1615-3375,1615-3383},
}

@article{HofmanovaKnollerSchratz:2020,
  author        = {Hofmanov{\'a}, Martina and Kn{\"o}ller, Marvin and Schratz, Katharina},
  title         = {Randomized exponential integrators for modulated nonlinear {Schr{\"o}dinger}
                   equations},
  journal       = {IMA J. Numer. Anal.},
  volume        = {40},
  number        = {4},
  pages         = {2143--2162},
  year          = {2020},
  doi           = {10.1093/imanum/drz050},
  url           = {https://doi.org/10.1093/imanum/drz050},
}

@article{MR0744922,
  author        = {Sanz-Serna, J. M.},
  title         = {Methods for the numerical solution of the nonlinear {S}chroedinger equation},
  journal       = {Math. Comp.},
  volume        = {43},
  number        = {167},
  pages         = {21--27},
  year          = {1984},
  doi           = {10.2307/2007397},
  url           = {https://doi.org/10.2307/2007397},
}

@article{MR2047194,
  author        = {Bao, Weizhu and Jin, Shi and Markowich, Peter A.},
  title         = {Numerical study of time-splitting spectral discretizations of nonlinear
                   {S}chr\"odinger equations in the semiclassical regimes},
  journal       = {SIAM J. Sci. Comput.},
  volume        = {25},
  number        = {1},
  pages         = {27--64},
  year          = {2003},
  doi           = {10.1137/S1064827501393253},
  url           = {https://doi.org/10.1137/S1064827501393253},
}

@article{MR2429878,
  author        = {Lubich, Christian},
  title         = {On splitting methods for {S}chr\"odinger-{P}oisson and cubic nonlinear
                   {S}chr\"odinger equations},
  journal       = {Math. Comp.},
  volume        = {77},
  number        = {264},
  pages         = {2141--2153},
  year          = {2008},
  doi           = {10.1090/S0025-5718-08-02101-7},
  url           = {https://doi.org/10.1090/S0025-5718-08-02101-7},
}

@article{BaoWang2024,
  author        = {Bao, Weizhu and Wang, Chushan},
  title         = {Optimal error bounds on the exponential wave integrator for the nonlinear
                   {S}chr\"odinger equation with low regularity potential and nonlinearity},
  journal       = {SIAM J. Numer. Anal.},
  volume        = {62},
  number        = {1},
  pages         = {93--118},
  year          = {2024},
  doi           = {10.1137/23M155414X},
  url           = {https://doi.org/10.1137/23M155414X},
}

@article {Bao:2026,
    AUTHOR = {Bao, Weizhu and Wang, Chushan},
     TITLE = {Error estimates of an exponential wave integrator for the
              nonlinear {S}chr\"{o}dinger equation with singular potential},
   JOURNAL = {SIAM J. Numer. Anal.},
  FJOURNAL = {SIAM Journal on Numerical Analysis},
    VOLUME = {64},
      YEAR = {2026},
    NUMBER = {4},
     PAGES = {1682--1704},
      ISSN = {0036-1429,1095-7170},
   MRCLASS = {65M15 (35Q55 81Q05)},
  MRNUMBER = {5116718},
       DOI = {10.1137/25M1748317},
       URL = {https://doi-org.ezproxy.lb.polyu.edu.hk/10.1137/25M1748317},
}

@article{PentlandEtAl2023,
  author        = {Pentland, Kamran and Tamborrino, Massimiliano and Samaddar, Debasmita and Appel,
                   Lynton C.},
  title         = {Stochastic parareal: an application of probabilistic methods to
                   time-parallelization},
  journal       = {SIAM J. Sci. Comput.},
  volume        = {45},
  number        = {3},
  pages         = {S82--S102},
  year          = {2023},
  doi           = {10.1137/21M1414231},
  url           = {https://doi.org/10.1137/21M1414231},
}

@article{PentlandTamborrinoSullivan:2023,
  author        = {Pentland, Kamran and Tamborrino, Massimiliano and Sullivan, T. J.},
  title         = {Error bound analysis of the stochastic parareal algorithm},
  journal       = {SIAM J. Sci. Comput.},
  volume        = {45},
  number        = {5},
  pages         = {A2657--A2678},
  year          = {2023},
  doi           = {10.1137/22M1533062},
  url           = {https://doi.org/10.1137/22M1533062},
}

@article{GattiglioEtAl2026,
  author        = {Gattiglio, Guglielmo and Grigoryeva, Lyudmila and Tamborrino, Massimiliano},
  title         = {{Prob-GParareal}: a probabilistic numerical parallel-in-time solver for
                   differential equations},
  journal       = {J. Mach. Learn. Res.},
  volume        = {27},
  number        = {201},
  pages         = {1--63},
  year          = {2026},
  url           = {https://jmlr.org/papers/v27/25-2146.html},
}

@article{TrefethenWeideman2014,
  author        = {Trefethen, Lloyd N. and Weideman, J. A. C.},
  title         = {The exponentially convergent trapezoidal rule},
  journal       = {SIAM Rev.},
  volume        = {56},
  number        = {3},
  pages         = {385--458},
  year          = {2014},
  doi           = {10.1137/130932132},
  url           = {https://doi.org/10.1137/130932132},
}

\end{document}